\documentclass[11pt]{amsart}
\usepackage[hmargin=.9in,vmargin=.8in]{geometry}
\usepackage{amsmath,amsfonts,amssymb,amsthm,color}
\IfFileExists{microtype.sty}{\usepackage{microtype}}{}
\usepackage[hidelinks]{hyperref}
\newtheorem{theorem}{Theorem}[section]
\newtheorem{lemma}[theorem]{Lemma}
\newtheorem{remark}[theorem]{Remark}
\newtheorem{example}[theorem]{Example}
\newtheorem{maintheorem}{Theorem}

\newtheorem{maincorollary}[maintheorem]{Corollary}
\newcommand{\K}{\mathcal K}
\newcommand{\Q}{\mathcal Q}
\newcommand{\Oinf}{\mathcal O_\infty}
\newcommand{\op}{\mathrm{op}}
\DeclareMathOperator{\Prim}{Prim}
\newcommand{\Cstar}{\(C^*\)}
\newcommand{\II}{\mathrm{II}}
\newcommand{\III}{\mathrm{III}}
\newcommand{\OO}{\mathcal O_\infty}

\newcommand{\id}{\operatorname{id}}
\newcommand{\mkn}{\mathbb M_{k(n)}}

\newcommand{\bZ}{\mathbb{Z}}
\newcommand{\bQ}{\mathbb{Q}}

\newcommand{\bC}{\mathbb{C}}

\newcommand{\bT}{\mathbb{T}}

\newcommand{\cB}{\mathcal{B}}

\newcommand{\cO}{\mathcal{O}}

\newcommand{\cA}{\mathcal{A}}

\newcommand{\cR}{\mathcal{R}}
\newcommand{\cQ}{\mathcal{Q}}

\title{A simple purely-infinite \(C^*\)-algebra not anti-isomorphic to itself}
\author{Mehdi Moradi}
\address{Department of Mathematics, University of Toronto, Toronto, Ontario, Canada M5S 2E4}
\email{mehdi.moradi@utoronto.ca}
\date{November 22, 2026}

\begin{document}

\begin{abstract}
We construct simple separable unital exact purely infinite \(C^*\)-algebras which remain stably distinct from their opposites after tensoring with any UHF algebra. In the UCT class we prescribe both \(K\)-groups and the unit class. We also obtain continuum many examples with vanishing \(K\)-theory and nonzero identity in \(KK\). The same obstruction gives tracially AF and projectionless examples whose unique traces generate the hyperfinite type \(\II_1\) factor.
\end{abstract}


\maketitle

\section*{Introduction}
In 1967, Richard Kadison posed his famous ``Problems on von Neumann Algebras'', also known as the Baton Rouge problems \cite{Kadison}. Among them he asked whether there is a type \(\II_1\) factor which is not anti-isomorphic to itself. Alain Connes answered this question affirmatively in 1975. His work gave examples both of type \(\III\) \cite{Connes1975} and of type \(\II_1\) \cite{Connes75}.

A key to this landmark result in the finite case is an abelian group known as Connes' \(\chi\)-invariant,
\[
 \chi(M)=
 \frac{\operatorname{Ct}(M)\cap\overline{\operatorname{Inn}(M)}}
      {\operatorname{Inn}(M)}.
\]
Here \(\operatorname{Ct}(M)\) denotes the centrally trivial automorphisms and the closure is taken in the topology of pointwise norm convergence on the predual. What matters for the opposite-algebra problem is the information one can recover from the automorphisms representing these classes. To see how complex conjugation enters, suppose \(\alpha\) has outer period \(n\). Then
\[
 \alpha^n=\operatorname{Ad}(u),\qquad
 \alpha(u)=\lambda u,\qquad \lambda^n=1.
\]
In \(M^\op\) the implementing unitary is \(u^*\), and
\(\alpha(u^*)=\overline{\lambda}u^*\). The difficulty is to single out a nonreal obstruction scalar intrinsically. In Viola's variation of Connes' construction, \(\chi(M)\cong\mathbb Z/9\), and its unique subgroup of order three allows one to recover such an obstruction \cite[Sections 5 and 6]{Viola}.

How does one pass from these factors to simple separable \(C^*\)-algebras? Phillips \cite[Theorem 2.2]{Phillips2004} constructed a weakly dense simple separable unital subalgebra of Connes' factor with a unique tracial state. The point of uniqueness is that an isomorphism with the opposite must preserve the trace and hence extend to the weak closures. Writing \(M_\tau=\pi_\tau(A)''\), we have
\[
 A\cong A^\op
 \quad\Longrightarrow\quad
 M_\tau\cong M_\tau^\op .
\]
Exploiting Connes' ideas, Phillips and Viola obtained simple, separable, unital, exact tracial examples. Their first construction realizes Viola's factor as the tracial weak closure of an explicit crossed product by \(\mathbb Z/3\) \cite{PhillipsViola13}. Their subsequent work gives large classes of examples with control over \(K\)-theory and the universal coefficient theorem (UCT) \cite{PhillipsVio2024}.

Their method stops short of constructing quasidiagonal examples. Indeed, for a simple separable unital exact algebra with a unique trace, quasidiagonality makes that trace amenable \cite{Brown2006,BO}. Its weak closure, when infinite dimensional, is then the hyperfinite type \(\II_1\) factor, henceforward denoted by \(\cR\) \cite{Connes1976}. Even a unital embedding into \(\cR\) would force the same conclusion, by uniqueness of the trace and the trace-preserving conditional expectation onto the weak closure. Since \(\cR\cong\cR^\op\), one has to look elsewhere for the obstruction in this case.

In a different direction, the work of Dixmier and Douady \cite{DD} supplies a topological obstruction. Phil Green proved that taking the opposite negates the Dixmier--Douady invariant of a continuous-trace algebra, as Rosenberg records in \cite[proof of Proposition 3.1]{Rosenberg1989}. If \(A\) has spectrum \(X\), then
\[
 \operatorname{DD}(A^\op)=-\operatorname{DD}(A)
 \quad\text{in }H^3(X,\mathbb Z).
\]
The sign has a familiar origin. In the bundle picture, passing to the opposite conjugates the circle-valued cocycle defining the class. Complex conjugation on the circle is inversion, which becomes negation in integral cohomology. As in the factor case, we must still account for the symmetries of the object carrying the invariant. Here an isomorphism induces a homeomorphism \(h\) of \(X\), so we must rule out
\[
 h^*\operatorname{DD}(A)=-\operatorname{DD}(A).
\] Phillips \cite{Phillips2001} constructed examples for which even stable isomorphism to the opposite fails. Continuous-trace algebras are nuclear, but as soon as the spectrum has more than one point they have nontrivial ideals.

The same conjugation occurs for groupoid algebras. Buss and Sims
\cite[Theorem 2.1]{BS} showed that for a locally compact, locally Hausdorff
groupoid \(G\) with Hausdorff unit space and a Haar system, inversion gives
\[
 C^*(G)^\op\cong C^*(G),\qquad C_r^*(G)^\op\cong C_r^*(G).
\]
Indeed, on \(C_c(G)\) the map sends \(f\) to \(g\mapsto f(g^{-1})\).
In the presence of a twist one must also conjugate the twist
\cite[Theorem 3.1 and Remarks 3.2--3.3]{BS}. For a circle-valued continuous
\(2\)-cocycle \(\sigma\), for instance,
\[
 C_r^*(G,\sigma)^\op\cong C_r^*(G,\overline{\sigma}),
\]
and similarly for the full algebra. This is the groupoid analogue
of Green's formula.

Dadarlat, Hirshberg and Phillips brought this idea into the simple nuclear setting by considering group actions \cite[Theorems 3.1 and 3.2]{DHP}. They constructed circle actions on a simple unital AH-algebra and on a unital Kirchberg algebra for which
\[
 A^{\mathbb T}\not\cong (A^{\mathbb T})^\op .
\]
An equivariant isomorphism to the opposite would restrict to an isomorphism of these fixed point algebras. Of particular importance to us is their construction in \cite[Remark 4.2]{DHP}, where they use the higher characteristic classes of Dadarlat and Pennig \cite{DP2,DP} to distinguish a bundle over \(\mathbb T^{15}\) from its opposite.

There is also a set-theoretic approach to the nuclear problem. Assuming Jensen's diamond principle \(\diamondsuit_{\omega_1}\), Farah and Hirshberg \cite[Theorem 1.1]{FH} constructed simple unital nuclear nonseparable algebras which are not isomorphic to their opposites. Their examples can be taken to be inductive limits of copies of the CAR algebra or of \(\mathcal O_2\).

We return to the separable problem. Our idea is to recover the bundle of Dadarlat, Hirshberg and Phillips from an ideal in a tensor product associated to the algebra. Once one tensor factor is fixed, every isomorphism induces an isomorphism of these ideals. This plays the role of restriction to the fixed point algebra above, and requires no action. In particular, we shall detect the obstruction even when the trace closure is \(\cR\).

The results of the Elliott classification program put a sharp restriction on purely infinite examples. By the Kirchberg--Phillips theorem \cite{KP}, a unital Kirchberg algebra satisfying the UCT is isomorphic to its opposite, since passage to the opposite preserves both \(K\)-groups and the class of the unit. Phillips and Viola ask whether a simple separable unital purely infinite algebra can fail to be isomorphic to its opposite \cite[Question 7.4]{PhillipsVio2024}. Our first result answers this question. We can even prescribe the same invariant as in the classification theorem.
\begin{maintheorem}\label{thm:pure}
For any countable abelian groups \(G_0,G_1\) and \(u\in G_0\), there is a simple separable unital exact purely infinite \(\OO\)-absorbing \(C^*\)-algebra \(\cA\) satisfying the UCT, with \((K_0(\cA),[1_\cA],K_1(\cA))\cong(G_0,u,G_1)\). For every UHF algebra \(U\), including \(\mathbb C\) and \(\mathcal Q\), \(\cA\otimes U\) is not stably isomorphic to its opposite.
\end{maintheorem}
Applying the same realization theorem (Theorem~\ref{thm:realization}) to mapping cones gives the following family.
\begin{maincorollary}\label{cor:zero-kk}
There are continuum many mutually stably distinct, simple,
separable, unital, exact, purely infinite algebras absorbing
\(\mathcal Q\) and \(\OO\), all with \(K_0=K_1=0\), such that
\([\id_\cA]\ne0\) in \(KK(\cA,\cA)\). None is stably isomorphic to
the opposite of any member of the family. The canonical map
\[
 KK(\cA,\cA)\longrightarrow
 \bigoplus_{i=0,1}\operatorname{Hom}_{\mathbb Z}(K_i(\cA),K_i(\cA))
\]
kills the nonzero identity class, while both algebraic terms
that would occur in the UCT sequence vanish.
\end{maincorollary}

In the same vein, it is important to realize Elliott invariants of tracially AF (TAF) algebras in the class of simple, separable, unital, exact algebras, to shed some light on the reach of classification beyond the nuclear case. We shall also obtain a Jiang--Su-like example by changing the building blocks in our TAF construction to dimension-drop algebras. As in the construction of Jiang and Su \cite{JS}, the endpoint conditions allow us to control projections. The following algebra has the Elliott invariant of the Jiang--Su algebra and answers Phillips and Viola's Question~7.3 in \cite{PhillipsVio2024}.

\begin{maintheorem}\label{thm:projectionless}
There is a simple separable unital exact $C^*$-algebra $\cA$ with a
unique tracial state. The unit map $\bC\to \cA$ is a $KK$-equivalence, and
\[
 (K_0(\cA),K_0(\cA)^+,[1_\cA],K_1(\cA))
     \cong(\bZ,\bZ_{\geq0},1,0).
\]
The algebra $\cA$ is stably finite, and its only projections are $0$
and $1$. Moreover, for $U$ a UHF algebra, if $E=U$ or $E=U\otimes\cO_\infty$, then $\cA\otimes E$ is not
stably isomorphic to its opposite. 
\end{maintheorem}
Returning to matrix building blocks, we answer another question posed by Phillips and Viola \cite[Question 7.2]{PhillipsVio2024}. For every integer \(q\geq2\) we obtain a TAF example which is weakly dense in \(\cR\), a self-opposite von Neumann algebra.
\begin{maincorollary}\label{thm:finite}
For every integer \(q\geq2\), there is a simple separable unital exact monotracial TAF \(C^*\)-algebra \(\cB\) satisfying the UCT, with
\[
 K_1(\cB)\cong0,\qquad
 K_0(\cB)\cong\bZ[1/q].
\]
For every UHF algebra \(U\), including \(\mathbb C\) and the universal UHF algebra \(\mathcal Q\), \(\cB\otimes U\) is not stably isomorphic to its opposite.
\end{maincorollary}

Combining these four results with Buss and Sims \cite{BS}, we obtain a further restriction on our examples.
Since \((A\otimes\K)^\op\cong A^\op\otimes\K\), none of them
is stably isomorphic to an untwisted full or reduced groupoid
\(C^*\)-algebra as above. This argument leaves open the possibility
of twisted groupoid models.

The rest of this introduction is devoted to describing the invariant and the ideas behind the constructions. In \cite[Theorem 5.6]{MA} we exhibited simple, separable, unital, exact TAF algebras which are not \(KK\)-equivalent to any nuclear algebra and hence fail to satisfy the UCT. The starting point was the reduced group algebra of a suitable infinite hyperbolic Kazhdan group. The key observation, due to Skandalis \cite{Skan88}, is that to disprove the UCT for \(A\) it suffices to find a separable \(C^*\)-algebra \(C\) for which
\[
 \begin{aligned}
 J_C(A)&=\ker\bigl(C\otimes_{\max}A\longrightarrow C\otimes A\bigr),\\
 K_*(J_C(A))&\ne0.
 \end{aligned}
\]
For instance, one can compare the two tensor norms on \(A\odot A\) by taking \(C=A\).

Starting with an exact example detected in this way, we first pass to the suspension. This gives a quasidiagonal algebra \cite{Voi} and shifts the nonzero \(K\)-class by one degree. Matrix approximations then give a residually finite-dimensional extension by a direct sum of matrix algebras. Finally we use the inductive limit construction of Dadarlat \cite{Dad00}, as developed by Brown \cite{Brown2006}, to obtain a TAF algebra. In \cite{MA} we used the version of this construction employed by Niu and Wang \cite{NW} in their example of a TAF algebra which does not absorb the Jiang--Su algebra. The point for us was to keep the obstruction through all three steps.

In trying to realize Elliott invariants in this way, we found Skandalis' obstruction more useful than we had expected. We now keep \(C\) fixed, even when we replace \(A\) by \(A^\op\).
The \(K\)-groups of this ideal detect failure of the UCT in Corollary~\ref{cor:zero-kk}. For the
opposite-algebra problem we use the ideal itself. If \(R\cong R^\op\)
and \(T\) is a nuclear algebra of sections of a bundle, then
\[
 \begin{aligned}
 J_C(R\otimes T)&\cong J_C(R)\otimes T,\\
 J_C((R\otimes T)^\op)&\cong J_C(R)\otimes T^\op .
 \end{aligned}
\]
We choose \(R\) so that \(J_C(R)\) contains a copy of the compact
operators as an ideal. This gives an open part of the primitive
spectrum on which one can recover the bundle. An isomorphism may
move this open set. Lemma~\ref{lem:slice} and the fibre comparison
following it explain how to handle this ambiguity.

How do we make the algebra simple without losing the bundle?
In each construction we use diagonal maps. One summand carries
the entire comparison ideal. We can use all the other summands
to arrange simplicity and control traces and \(K\)-theory.

\section{Preliminaries}

\subsection{Notation and tensor comparison}\label{sec:comparison}
All homomorphisms of \(C^*\)-algebras are complex-linear
\(*\)-homomorphisms. Write \(\K=\K(\ell^2(\mathbb N))\) and
\(\Q\) for the universal UHF algebra. We use the spatial tensor
product unless the maximal norm is indicated. We write
\[
 A\cong_{\rm st} D\quad\Longleftrightarrow\quad
 A\otimes\K\cong D\otimes\K .
\]
The opposite algebra has the same underlying complex Banach space,
with multiplication and involution given by
\[
 a^\op b^\op=(ba)^\op,\qquad (a^\op)^*=(a^*)^\op .
\]
Thus \(A\cong A^\op\) means that \(A\) admits a complex-linear
\(*\)-anti-automorphism. We use the canonical identifications
\[
 (A\otimes D)^\op\cong A^\op\otimes D^\op,\qquad
 M_n(A)^\op\cong M_n(A^\op),
\]
where the second map transposes the matrix indices.

\subsubsection{The comparison ideal.}
For a fixed \(C\), the identity on the algebraic tensor product
extends to a quotient map \(q_{C,A}\). Write \(J_A=J_A(A)\).
The defining extension is
\[
 0\longrightarrow J_C(A)\longrightarrow C\otimes_{\max}A
 \xrightarrow{q_{C,A}} C\otimes A\longrightarrow0 .
\]
For \(\varphi:A\to D\), naturality gives
\[
 q_{C,D}(\id_C\otimes_{\max}\varphi)
   =(\id_C\otimes\varphi)q_{C,A},\qquad
 J_C(\varphi)=(\id_C\otimes_{\max}\varphi)|_{J_C(A)} .
\]
In particular an isomorphism \(A\to A^\op\) induces
\(J_C(A)\cong J_C(A^\op)\), with the same \(C\) on both sides.

\begin{lemma}\label{lem:nuclear}
For a nuclear \(C^*\)-algebra \(N\) there is a natural identification
\begin{equation}\label{eq:nuclear}
 J_C(A\otimes N)=J_C(A)\otimes N .
\end{equation}
\end{lemma}
\begin{proof}
Associativity and nuclearity give
\[
 C\otimes_{\max}(A\otimes N)
 \cong (C\otimes_{\max}A)\otimes N,\qquad
 q_{C,A\otimes N}=q_{C,A}\otimes\id_N
\]
under the natural identifications. Tensoring the defining extension
by \(N\) preserves exactness, so the kernel is as asserted.
\end{proof}

In particular \(J_C(M_n(A))\cong M_n(J_C(A))\), and
\[
 A\cong_{\rm st}D\quad\Longrightarrow\quad
 J_C(A)\cong_{\rm st}J_C(D).
\]
Since \(U\otimes\Q\cong\Q\) for every UHF algebra \(U\), including
matrix algebras, a single comparison after tensoring by \(\Q\)
will suffice for all the UHF assertions.

\subsubsection{Extensions.}
Assume henceforth that \(C\) is exact. For an extension
\(0\to I\to A\to D\to0\), consider the diagram
\[
\begin{array}{ccccccccc}
0&\longrightarrow&C\otimes_{\max}I&\longrightarrow&C\otimes_{\max}A&
 \longrightarrow&C\otimes_{\max}D&\longrightarrow&0\\
 &&\downarrow q_{C,I}&&\downarrow q_{C,A}&&\downarrow q_{C,D}\\
0&\longrightarrow&C\otimes I&\longrightarrow&C\otimes A&
 \longrightarrow&C\otimes D&\longrightarrow&0 .
\end{array}
\]
The top row is always exact. Exactness of \(C\) gives the bottom
row. All three vertical maps are onto, so the snake lemma gives
\[
 0\longrightarrow J_C(I)\longrightarrow J_C(A)
 \longrightarrow J_C(D)\longrightarrow0 .
\]
We will repeatedly use the two consequences
\[
 \begin{aligned}
 I\text{ nuclear}&\quad\Longrightarrow\quad J_C(A)\cong J_C(D),\\
 D\text{ nuclear}&\quad\Longrightarrow\quad J_C(I)\cong J_C(A).
 \end{aligned}
\]
Also, any map factoring through a nuclear algebra induces zero on
\(J_C\). For example, if
\(\varphi=\operatorname{diag}(\varphi_1,\ldots,\varphi_m)\)
and all but the first entry factor through nuclear algebras, then
\[
 J_C(\varphi)(z)=
 \operatorname{diag}\bigl(J_C(\varphi_1)(z),0,\ldots,0\bigr).
\]

\subsubsection{Inductive limits with retractions.}
Let \(A=\varinjlim(A_n,\alpha_n)\), with stage maps \(\iota_n\).
In our constructions there are completely positive contractive
(c.p.c.) maps
\[
 r_{n+1,n}:A_{n+1}\longrightarrow A_n,\qquad
 r_{n+1,n}\alpha_n=\id_{A_n}.
\]
The composites \(r_{m,n}=r_{n+1,n}\cdots r_{m,m-1}\) satisfy
\(r_{m+1,n}\alpha_m=r_{m,n}\). Hence they extend to maps
\(r_n:A\to A_n\) such that
\[
 r_n\iota_n=\id_{A_n},\qquad
 \lim_n\|\iota_n r_n(a)-a\|=0\quad(a\in A).
\]
Indeed, the second equality holds eventually with zero error on
each stage.

A c.p.c.\ map tensors contractively with the identity for either
tensor norm. For the maximal norm one uses the commuting
Stinespring dilation. Applying this to \(r_n\) proves that both
stage products sit isometrically in the corresponding limit
products. For \(z\in C\otimes_{\max} A_n\) and \(w\in J_C(A)\),
\[
 \operatorname{dist}(z,J_C(A_n))
 =\|q_{C,A_n}(z)\|
 \leq \|(\id_C\otimes_{\max}\iota_n)(z)-w\|.
\]
Approximating \(w\) by stage elements proves
\begin{equation}\label{eq:kernel-limit}
 J_C(A)\cong\varinjlim\bigl(J_C(A_n),J_C(\alpha_n)\bigr).
\end{equation}
In particular, for \(k_n\to\infty\), the system
\[
 M_{k_n}(L)\longrightarrow M_{k_{n+1}}(L),\qquad
 z\longmapsto\operatorname{diag}(z,0)
\]
has limit \(\K\otimes L\). The retractions also pass to opposites,
since matrix transposition identifies the corresponding positive cones.

\subsubsection{The UCT and the identity in \(KK\).}
A \(KK\)-equivalence is a class invertible under the Kasparov
product. We use the bootstrap category in \(KK\), the localizing
subcategory generated by \(\mathbb C\). Its separable objects
are precisely the algebras satisfying the Rosenberg--Schochet
universal coefficient theorem \cite{RS}. For such a source \(A\) and any
separable \(D\), the degree-zero sequence is
\[
\begin{aligned}
0\longrightarrow
 &\bigoplus_{i=0,1}\operatorname{Ext}^1_{\mathbb Z}
        (K_i(A),K_{i+1}(D))
 \longrightarrow KK(A,D)\\
 &\xrightarrow{\ \Gamma\ }
 \bigoplus_{i=0,1}\operatorname{Hom}_{\mathbb Z}
        (K_i(A),K_i(D))\longrightarrow0 ,
\end{aligned}
\]
with indices modulo two. Here \(\Gamma([\varphi])=\varphi_*\).
We use surjectivity with a nuclear bootstrap source and a possibly
nonnuclear target in Corollary~\ref{cor:zero-kk}.

A semisplit extension, meaning one admitting a c.p.c.\ section of
the quotient map, gives an exact triangle in \(KK\). Thus if two
terms belong to the bootstrap category, so does the third. For
the inductive systems above the maps \(r_n\) give admissibility
in the sense of Meyer--Nest \cite[Proposition 2.6 and Lemma 2.7]{MN}. In particular
there is a telescope triangle
\[
 \bigoplus_n A_n\xrightarrow{1-\alpha_{\oplus}}\bigoplus_n A_n
 \longrightarrow A\longrightarrow S\bigoplus_n A_n ,
 \qquad \alpha_{\oplus}|_{A_n}=\alpha_n:A_n\to A_{n+1},
\]
where \(SD=C_0((0,1),D)\). This proves permanence of
bootstrap membership for these systems. A compatible family of
stagewise \(KK\)-equivalences gives an isomorphism of the first
two terms of the telescope triangles, hence a \(KK\)-equivalence
of the limits.

For the obstruction of Skandalis consider the two functors
\[
 F_{\max}(A)=K_*(C\otimes_{\max}A),\qquad
 F_{\min}(A)=K_*(C\otimes A).
\]
Both are stable, homotopy invariant and split exact. Indeed both
tensor products preserve split extensions and agree on tensoring
with \(\K\) or \(C([0,1])\). By the universal property of \(KK\),
both functors and their natural comparison descend to \(KK\).
For \(A\) in the bootstrap category, choose a \(KK\)-equivalent
nuclear model. Comparison is an isomorphism on that model and
therefore on \(A\). The six-term sequence gives
\[
 A\text{ satisfies the UCT}\quad\Longrightarrow\quad K_*(J_C(A))=0.
\]
A second application, valid for every separable \(A\), is
\begin{equation}\label{eq:identity-test}
 [\id_A]=0\ \Longrightarrow\
 F_{\max}(A)=F_{\min}(A)=0\ \Longrightarrow\ K_*(J_C(A))=0 .
\end{equation}
Indeed an additive functor sends a zero identity to a zero identity.
Thus a nonzero class in \(K_*(J_C(A))\) detects \([\id_A]\) even
when \(K_*(A)=0\).

\subsubsection{Projections, absorption and the range theorem.}
A projection \(p\) is full in \(D\) if \(\overline{\operatorname{span}(DpD)}=D\).
It is properly infinite if it contains two orthogonal subprojections
each Murray--von Neumann equivalent to \(p\). In the simple case
pure infiniteness means that every nonzero hereditary subalgebra
contains an infinite projection. We shall use two consequences
of the projection theory of simple purely infinite algebras
\cite{Cuntz,KP}. For such a separable \(D\),
\[
 \begin{aligned}
 K_0(D)&=\{[p]:0\ne p=p^*=p^2\in D\otimes\K\},\\
 [p]=[q]&\quad\Longleftrightarrow\quad p\sim q
       \qquad(p,q\ne0\text{ in }D\otimes\K).
 \end{aligned}
\]
In particular the zero class also has a nonzero representative.
For any such projection \(p\), L.~G.~Brown's stable isomorphism theorem
\cite[Theorem 2.8]{BrownStable} and fullness give
\[
 p(D\otimes\K)p\cong_{\rm st}D,\qquad
 [1_{p(D\otimes\K)p}]\longmapsto[p].
\]

Recall that a Kirchberg algebra is a separable, simple, nuclear,
purely infinite \(C^*\)-algebra. We use the range theorem
\cite[Theorem 4.2.5]{KP} in its unital UCT form. Given countable abelian groups
\(G_0,G_1\) and \(u\in G_0\), one can choose a UCT Kirchberg
algebra \(N\) with
\[
 (K_0(N),[1_N],K_1(N))\cong(G_0,u,G_1).
\]
We also use the following facts about the Cuntz algebras:
\[
 \begin{array}{c|ccc}
 D&K_0(D)&[1_D]&K_1(D)\\ \hline
 \mathcal O_2&0&0&0\\
 \Oinf&\mathbb Z&1&0
 \end{array}
 \qquad
 \Oinf\otimes\Oinf\cong\Oinf .
\]
The unit inclusion \(\mathbb C\to\Oinf\) is a \(KK\)-equivalence.
Thus for every separable \(H\), exterior product gives
\[
 K_*(H)\xrightarrow{\ \cong\ }K_*(H\otimes\Oinf),
 \qquad x\longmapsto x\boxtimes[1_{\Oinf}].
\]
An algebra absorbs \(D\) if it is isomorphic to its tensor product
with \(D\). A simple separable \(\Oinf\)-absorbing algebra is
purely infinite \cite{KR}. Absorption of \(\Oinf\) passes to full corners \cite[Corollary 3.1]{TW}.

For later computations we record the UHF convention. Given positive
integers \(d_n\mid d_{n+1}\), use unital diagonal inclusions and set
\[
 U=\varinjlim M_{d_n},\qquad
 (K_0(U),[1_U],K_1(U))
 =\left(\bigcup_n d_n^{-1}\mathbb Z,1,0\right).
\]
Indeed a projection of rank \(r\) at stage \(n\) represents \(r/d_n\).
The choices \(d_n=q^n\) and \(d_n=n!\) give \(M_{q^\infty}\)
and \(\Q\), respectively. By matrix stability and continuity,
\[
 K_i(A\otimes M_{q^\infty})=K_i(A)\otimes_{\mathbb Z}\mathbb Z[1/q],
 \qquad
 K_i(A\otimes\Q)=K_i(A)\otimes_{\mathbb Z}\mathbb Q .
\]

\subsection{Kazhdan groups}
Write \(w_g\) for the canonical unitary in \(C^*(\Gamma)\)
and \(\lambda_g\) for its image in \(C_r^*(\Gamma)\).
For a unitary representation \(\sigma\) put
\[
 H_\sigma^\Gamma
 =\{\xi\in H_\sigma:\sigma(g)\xi=\xi\text{ for all }g\in\Gamma\}.
\]
A discrete group has property (T) if there are a finite set
\(F\subseteq\Gamma\) and \(\kappa>0\) such that, for every \(\sigma\),
\[
 \|\xi\|=1,\qquad
 \max_{g\in F}\|\sigma(g)\xi-\xi\|<\kappa
 \quad\Longrightarrow\quad H_\sigma^\Gamma\ne0 .
\]
Equivalently, the trivial representation is isolated in the Fell
topology. We recall the projection form of this condition.

\begin{theorem}[Kazhdan projection]\label{thm:struc}
If \(\Gamma\) has property (T), there is a central projection
\(p_\Gamma\in C^*(\Gamma)\) such that
\[
 \sigma(p_\Gamma)=P_{H_\sigma^\Gamma},\qquad
 C^*(\Gamma)=\mathbb C p_\Gamma\oplus\ker(1_\Gamma),
\]
where \(1_\Gamma\) denotes the trivial character.
\end{theorem}
\begin{proof}
Apply the defining inequality to the representation on
\((H_\sigma^\Gamma)^\perp\). For
\(\Delta_F=\sum_{g\in F}(1-w_g)^*(1-w_g)\) we obtain
\[
 \langle\sigma(\Delta_F)\xi,\xi\rangle
 =\sum_{g\in F}\|\xi-\sigma(g)\xi\|^2
 \geq\kappa^2\|\xi\|^2\qquad(\xi\perp H_\sigma^\Gamma).
\]
On \(H_\sigma^\Gamma\) the operator vanishes. Thus zero is isolated
in the full spectrum and \(p_\Gamma=1_{\{0\}}(\Delta_F)\) works.
Since \(w_gp_\Gamma=p_\Gamma=p_\Gamma w_g\) for every \(g\),
we have \(xp_\Gamma=1_\Gamma(x)p_\Gamma\), proving the splitting.
\end{proof}

Take an infinite countable exact Kazhdan group with trivial amenable
radical. Throughout the paper put
\[
 R=C_r^*(\Gamma),\qquad C=R^\op,\qquad J=J_C(R).
\]
The following two properties will be used separately.
Complex-linear transpose in the regular basis gives the first,
and the unique trace theorem \cite{BreKaKeOz2017} gives the second:
\[
 R\xrightarrow{\ \cong\ }R^\op,\quad
 \lambda_g\longmapsto(\lambda_{g^{-1}})^\op,\qquad
 T(R)=\{\tau\},\quad \tau(\lambda_g)=\delta_{g,e}.
\]

The argument below is related to the compact-operator arguments of
Connes and Skandalis \cite{Connes1976,Skan88}.

\begin{lemma}\label{lem:compacts}
The ideal \(J\) contains a closed two-sided ideal
\(I\cong\K(\ell^2\Gamma)\).
\end{lemma}
\begin{proof}
Let \(p_\Gamma\) be the projection of Theorem~\ref{thm:struc}. Flip the two tensor factors. In \(R\otimes_{\max}R^\op\) put
\[
 u_g=\lambda_g\otimes1,\qquad
 v_g=1\otimes(\lambda_{g^{-1}})^\op,\qquad
 \pi_\Delta(w_g)=u_gv_g,\qquad p=\pi_\Delta(p_\Gamma).
\]
The commuting representations \(u,v\) make \(\pi_\Delta\) a
homomorphism on the full group algebra.

In the faithful spatial product representation the diagonal acts
on \(\ell^2(\Gamma\times\Gamma)\) by
\[
 \delta_{s,t}\longmapsto\delta_{gs,tg^{-1}} .
\]
All orbits are infinite. Hence the spatial image of \(p\) vanishes.
On the other hand, the left-right representation \(\beta\) of the
maximal product on \(\ell^2\Gamma\) satisfies
\[
 \beta(u_gv_h)\delta_s=\delta_{gsh^{-1}},\qquad
 \beta(p)\delta_e=\delta_e.
\]
Thus \(0\ne p\in J\).

To compute the ideal generated by \(p\), represent the maximal
product faithfully on a Hilbert space and take a unit vector
\(\xi\in pH\). The state
\(\omega_\xi(x)=\langle(x\otimes1)\xi,\xi\rangle\) satisfies
\[
 \begin{aligned}
 \omega_\xi(\lambda_g x\lambda_g^*)
 &=\langle u_gv_g(x\otimes1)(u_gv_g)^*\xi,\xi\rangle\\
 &=\omega_\xi(x).
 \end{aligned}
\]
It follows that \(\omega_\xi(\lambda_g x)=\omega_\xi(x\lambda_g)\).
Density gives traciality, so \(\omega_\xi=\tau\). Polarizing on
\(pH\) yields
\[
 p(x\otimes1)p=\tau(x)p,\qquad
 pu_gp=\delta_{g,e}p,\qquad v_gp=u_{g^{-1}}p.
\]
Consequently the elements \(e_{g,h}=u_gp u_h^*\) satisfy
\[
 e_{g,h}^*=e_{h,g},\qquad
 e_{g,h}e_{k,l}=\delta_{h,k}e_{g,l},\qquad
 u_sv_t e_{g,h}=e_{sgt^{-1},h}.
\]
Their closed span is therefore a two-sided ideal, contains \(p=e_{e,e}\),
and is isomorphic to the compact operators.
\end{proof}

\subsubsection{A retraction for hyperbolic groups.}
For the examples fix a torsion-free cocompact lattice
\(\Gamma<\mathrm{Sp}(2,1)\). This is a non-elementary
hyperbolic Kazhdan group. It is exact and has trivial amenable
radical, since the amenable radical
of a non-elementary hyperbolic group is finite.

Write \(q_{\rm Cal}\) for the quotient onto the Calkin algebra.
The Akemann--Ostrand property for hyperbolic groups
\cite{BO,Ozawa2004} says that the left-right representation
modulo the compacts factors through the spatial product:
\[
 q_{\rm Cal}\circ\beta=\bar\beta\circ q_{R,R^\op},
 \qquad
 \bar\beta:R\otimes R^\op\longrightarrow
 \mathcal B(\ell^2\Gamma)/\K(\ell^2\Gamma).
\]
Hence \(\beta(J)\subseteq\K(\ell^2\Gamma)\). Every nonidentity
conjugacy class is infinite, so the invariant subspace for
conjugation is \(\mathbb C\delta_e\). In particular
\[
 \beta(p)=P_{\mathbb C\delta_e},\qquad
 \beta(e_{g,h})\delta_s=\delta_{h,s}\delta_g.
\]
Identifying the ideal \(I\) of Lemma~\ref{lem:compacts} with \(\K\) by these matrix units, we obtain
\begin{equation}\label{eq:compact-retract}
 \K\xrightarrow{\ \iota\ }J\xrightarrow{\ \beta|_J\ }\K,
 \qquad \beta|_J\circ\iota=\id_{\K}.
\end{equation}
The inclusion gives the open slice used below. The retraction
will ensure that a Bott class survives in Corollary~\ref{cor:zero-kk}.

\begin{remark}
In
Lemma~\ref{lem:compacts} we used only the trivial representation.
In fact, each finite-dimensional irreducible representation gives
a copy of \(\K\).

We use non-elementary hyperbolic Kazhdan groups to prove non-UCT examples along the lines of \cite{MA}. We proved that \(C^*_r(G)\) fails the UCT for any ICC Kazhdan group. The details will appear elsewhere.  

\end{remark}

\subsection{Dadarlat--Pennig algebras}
Dadarlat and Pennig \cite{DP2,DP} extended the Dixmier--Douady classification from compact-operator fibres to stabilized strongly self-absorbing fibres.

A separable unital algebra \(D\ne\mathbb C\) is strongly self-absorbing
if there are an isomorphism \(\psi:D\to D\otimes D\) and unitaries
\(u_n\in D\otimes D\) such that
\[
 \lim_n\|u_n(d\otimes1)u_n^*-\psi(d)\|=0\qquad(d\in D).
\]
The examples used here are \(\Q,\Oinf\) and \(\Q\otimes\Oinf\).

Recall that a locally trivial bundle \(\mathcal E\) with fibre \(D\otimes\K\) looks over each member \(V\) of an open cover like the product \(V\times(D\otimes\K)\). The change-of-coordinates are point-norm continuous families of automorphisms. Write \(\Gamma_0(X,\mathcal E)\) for the algebra of continuous sections vanishing at infinity. On a compact base we omit the subscript. Evaluation at \(x\) recovers the fibre as the quotient by the sections vanishing at \(x\).

For the ordinary compact-operator fibre, the Dixmier--Douady class
classifies stable continuous-trace algebras over a fixed compact
finite complex \cite{RW}. Green's formula
\cite[proof of Proposition 3.1]{Rosenberg1989} and naturality give
\[
 \operatorname{DD}(\mathcal E^\op)=-\operatorname{DD}(\mathcal E),
 \qquad
 \operatorname{DD}(f^*\mathcal E)=f^*\operatorname{DD}(\mathcal E)
 \quad\text{in integral degree three}.
\]
For the rational fibre we shall use two operations on bundles. A map \(f:Y\to X\) gives a pullback with fibre \((f^*\mathcal E)_y=\mathcal E_{f(y)}\). Two bundles on the same base have a fibrewise tensor product, whose section algebra is the tensor product balanced over the scalar functions on the base. For \(D=\cQ\) or \(\cQ\otimes\cO_\infty\), the resulting fibre is again isomorphic to \(D\otimes\K\). We write \(E_D^1(X)\) for the group of bundle classes under this product. The characteristic classes below commute with pullback.
\begin{theorem}\label{thm:DP}
    Let $\cQ$ be the universal UHF algebra and $X$ a compact connected finite CW complex. The following are true.
    \begin{itemize}
        \item[(1)] All separable continuous fields of \Cstar-algebras with fibres isomorphic to $\cQ\otimes\K$ and base space $X$ are locally trivial. Their bundle classes form the abelian group $E_\cQ^1(X)$.
        \item[(2)] There is a homomorphism \[\delta_\cQ\colon E_\cQ^1(X)\to H^1(X,\bQ_+^\times)\oplus\bigoplus_{k\geq1}{H^{2k+1}(X,\bQ)}\] and similarly,
        \[\delta_{\cQ\otimes\cO_\infty}\colon E_{\cQ\otimes\cO_\infty}^1(X)\to H^1(X,\bQ^\times)\oplus\bigoplus_{k\geq1}{H^{2k+1}(X,\bQ)}.\]
The components in degrees \(2k+1\) are denoted by \(\delta_k\) for \(k\geq1\). Both maps are isomorphisms.
        \item[(3)] For \(A\in E_{\cQ}^1(X)\) (or \(A\in E^1_{\cQ\otimes\cO_\infty}(X)\)) we have
        \[
        \delta_k(A^\op)=(-1)^k\delta_k(A).
        \]
        \item[(4)] For \(A_1,A_2\in E^1_\cQ(X)\), we have
        \[
          A_1\cong_X A_2
          \quad\Longleftrightarrow\quad
          A_1\otimes\cO_\infty\cong_X A_2\otimes\cO_\infty ,
        \]
    \end{itemize}
    \begin{proof}
For (1), local triviality follows from \cite[Corollary 4.3]{DP} and the group structure from \cite[Theorem 3.8]{DP}. The rational computation in \cite[Corollary 4.5]{DP} gives (2). For (3), the adjoint identifies the opposite fibre complex-linearly with the conjugate fibre and commutes with transition maps. We may therefore apply the conjugation formula in \cite[Theorem 3.4]{DP2}. Assertion (4) is \cite[Corollary 4.9]{DP}.
    \end{proof}
\end{theorem}

\begin{example}\label{ex:bundles}
The following examples will serve as seeds for our constructions.
    \begin{itemize}
        \item[(1)] On \(\bT^{15}\) we use a locally trivial \(\cQ\otimes\K\)-bundle \(\cB\) with four nonzero characteristic classes, in degrees \(3,5,7,15\). No continuous self-map pulls its opposite back to \(\cB\). Tensoring with the trivial \(\cQ\otimes\K\)-bundle preserves the bundle class by Theorem~\ref{thm:DP}(1).
        \item[(2)] Write \(L_m=L(m,1)\) and let \(\eta_m\) be an orientation class in \(H^3(L_m,\bZ)\). On \(L_3\sqcup L_7\) take a stable continuous-trace algebra \(T_+\) with Dixmier--Douady class \((\eta_3,\eta_7)\). Then \(T_-=T_+^\op\) has class \((-\eta_3,-\eta_7)\).

    \end{itemize}
\end{example}
Write \(X=\mathbb T^{15}\), \(\mathcal E=\cB\) and \(T=\Gamma(X,\mathcal E)\). The section algebra is nuclear by local triviality. To specify Example~\ref{ex:bundles}(1), let \(x_1,\ldots,x_{15}\) be the coordinate generators of \(H^1(X,\bQ)\). Following Dadarlat, Hirshberg and Phillips \cite[Remark 4.2]{DHP}, put
\[
 a=x_1x_2x_3,\qquad b=x_4\cdots x_8,\qquad c=x_9\cdots x_{15}.
\]
Their cup product \(abc\) generates \(H^{15}(X,\bQ)\). By Theorem~\ref{thm:DP} we may prescribe trivial degree-one component and exactly four nonzero higher components. For \(d=(\delta_1,\delta_2,\delta_3,\delta_7)\) we obtain
\[
 d(\mathcal E)=(a,b,c,abc),\qquad
 d(\mathcal E^\op)=(-a,b,-c,-abc).
\]
Suppose \(f:X\to X\) pulls the first three opposite classes back to the original ones. Multiplicativity of pullback forces
\[
 f^*(-abc)=-f^*(-a)\,f^*(b)\,f^*(-c)=-abc\ne abc.
\]
This explains the choice of the fourth class. Reflection in one coordinate of the first block and one of the third already matches the first three. More generally inversion on a torus negates every ordinary degree-three class, so a single classical continuous-trace twist there cannot serve this purpose.

\subsubsection{The degree obstruction on a lens space.}
For Example~\ref{ex:bundles}(2) we use the convention
\[
 L_m=L(m,1)=S^3/(\mathbb Z/m),\qquad
 (z_1,z_2)\longmapsto(\zeta z_1,\zeta z_2),\quad
 \zeta=e^{2\pi i/m}.
\]
Let \(m\) be an odd prime. The Bockstein \(\beta_m\) is the connecting
homomorphism for the coefficient sequence
\[
 0\longrightarrow\mathbb Z/m
 \xrightarrow{\ \times m\ }\mathbb Z/m^2
 \longrightarrow\mathbb Z/m\longrightarrow0 .
\]
A generator \(x\in H^1(L_m;\mathbb F_m)\) corresponds to a nonzero
character of \(\pi_1(L_m)=\mathbb Z/m\). It cannot lift to
\(\mathbb Z/m^2\), since every element annihilated by \(m\) there
reduces to zero. Hence \(\beta_m x\ne0\). By Poincar\'e duality,
\(H^2(L_m;\mathbb F_m)\) is one-dimensional and
\(x\smile\beta_m x\) generates the top cohomology group.

If \(f:L_m\to L_m\) has \(f^*x=kx\), naturality gives
\[
 \begin{aligned}
 (\deg f)(x\smile\beta_m x)
 &=f^*(x\smile\beta_m x)\\
 &=kx\smile\beta_m(kx)=k^2(x\smile\beta_m x).
 \end{aligned}
\]
In particular
\begin{equation}\label{eq:lens-degree}
 \deg f\equiv k^2\pmod m,\qquad
 m\equiv3\pmod4\ \Longrightarrow\ \deg f\ne-1 .
\end{equation}
This is the reason for the choices \(3\) and \(7\).

\subsection{A consequence of Brouwer's invariance of domain theorem}\label{sec:slices}
An abstract isomorphism of section algebras may change the base coordinates. To recover the base, recall that \(\Prim A\) consists of the kernels of irreducible representations of \(A\). In the hull-kernel topology the open sets correspond to closed two-sided ideals via
\[
 I\longmapsto U_I=\{P\in\Prim A:I\not\subseteq P\}
      \cong\Prim I,\qquad P\longmapsto P\cap I
\]
where the last map describes the homeomorphism on \(U_I\). In particular an open singleton corresponds to a nonzero simple ideal. An isomorphism carries ideals to ideals and induces a homeomorphism of primitive spaces. Our spaces will be products in which one factor is a manifold and the other may fail to be Hausdorff. The following consequence of Brouwer's theorem singles out a copy of the manifold.
\begin{lemma}\label{lem:slice}
Let \(Z\) be a nonempty connected manifold without boundary of finite dimension, and let \(Y_0,Y_1\) be arbitrary spaces. A homeomorphism \(\phi:Z\times Y_0\to Z\times Y_1\) carries every slice \(Z\times\{y_0\}\) for an open singleton \(\{y_0\}\) onto a slice \(Z\times\{y_1\}\) for an open singleton \(\{y_1\}\).
\end{lemma}
\begin{proof}
Put \(W=\phi(Z\times\{y_0\})\). It is open and homeomorphic to \(Z\). Write
\[
 W_y=\{z:(z,y)\in W\},\qquad
 W=\bigsqcup_{y\in Y_1}W_y\times\{y\}.
\]
Each nonempty \(W_y\) is open in \(Z\). The inclusion \(z\mapsto(z,y)\) from \(W_y\) into \(W\) is a continuous injection of manifolds of the same dimension, hence open by invariance of domain. Connectedness of \(W\) leaves just one nonempty piece. Its label \(y_1\) is an open singleton since the product projection is open.

Apply the same containment argument to \(\phi^{-1}\) on the \emph{whole} open slice \(Z\times\{y_1\}\). For some \(y\in Y_0\) we get
\[
 Z\times\{y_0\}\subseteq\phi^{-1}(Z\times\{y_1\})
                   \subseteq Z\times\{y\}.
\]
Thus \(y=y_0\) and both inclusions are equalities.
\end{proof}
\subsubsection{Extension to manifolds with corners and recovery of the bundle.}

First allow disjoint unions of products on both sides, with possibly different connected second countable manifolds of the same dimension. Connectedness places \(W\) in a single product, and the proof still applies.

For manifolds with boundary or corners we modify just the openness argument. Each nonempty \(W_y\) contains a coordinate ball \(V\) in the interior of the target manifold. The injection \(V\to W\) is open. Indeed, near each image point compose with a chart of \(W\) into a quadrant and include the quadrant into Euclidean space. Invariance of domain gives openness there and hence in the chart. Thus \(V\times\{y\}\) is open in \(W\) and in the ambient product. Projection shows that \(\{y\}\) is open. Now every nonempty \(W_y\times\{y\}\) is open, including its boundary points, and the connectedness and inverse arguments apply as before.

\subsubsection{The primitive space of the comparison kernel.}
On each manifold \(Z_i\) let \(\mathcal E_i\) be a locally trivial bundle with fibre \(D=\Q\otimes\K\), obtained by pullback from a compact base, and put \(T_i=\Gamma_0(Z_i,\mathcal E_i)\). We also allow the trivial bundle. The algebras to be compared have the form
\[
 \bigoplus_i (T_i\otimes L),\qquad L=J\otimes\K\otimes\Q\otimes N,
 \qquad N=\mathbb C\ \text{or}\ \Oinf ,
\]
with the same \(N\) on both sides. Use primes for the data on the other side, which may involve opposite bundles. We claim that
\[
 \Prim(T_i\otimes L)\cong Z_i\times\Prim L.
\]
To see this, first observe that \(I\mapsto D\otimes I\) identifies the ideals of \(L\) and \(D\otimes L\). For the UHF factor, intersect an ideal of \(\Q\otimes L\) with the stages \(M_{d_n}\otimes L\). Each intersection has the form \(M_{d_n}\otimes I_n\), and compatibility gives \(I_n=I_{n+1}\). The union of the intersections is dense in the ideal. Indeed, after dividing out its closure the further quotient map is isometric on every matrix stage, hence everywhere. Stabilization has the same ideal correspondence. This lattice identification preserves prime ideals, which are precisely the primitive ideals here by separability.

Over a trivializing open set \(V\subset Z_i\) the section ideal is \(C_0(V)\otimes D\otimes L\). Its primitive ideals are indexed by
\[
 (z,P)\in V\times\Prim L,\qquad
 \{s:s(z)\in D\otimes P\}.
\]
Indeed, the central scalar functions act in each irreducible representation by evaluation at a point. To check the topology, elementary tensors give open rectangles, and these generate the product topology. Conversely, suppose \(s(z)\notin D\otimes P\). Choose \(\varepsilon>0\) smaller than its quotient norm. The condition
\[
 \|s(z)+(D\otimes P')\|>\varepsilon
\]
is open in \(P'\), since it says that \((|s(z)|-\varepsilon)_+\notin D\otimes P'\). Whenever also \(\|s(z')-s(z)\|<\varepsilon\), we have \(s(z')\notin D\otimes P'\). Thus each basic open set defined by a section is open in the product topology. Changes of coordinates act on \(D\) and preserve every \(D\otimes P\). The local identifications therefore agree on overlaps.

\subsubsection{Recovering the bundle from one slice.}
The compact ideal of \(J\) gives a simple ideal
\[
 L_0=\K\otimes\K\otimes\Q\otimes N\ \subseteq L.
\]
Let \(\{y_0\}\) be its open singleton. Suppose the two direct sums are isomorphic. By the slice argument the induced homeomorphism sends \(Z_i\times\{y_0\}\) onto \(Z'_j\times\{y_1\}\) for some \(j\) and some open singleton \(\{y_1\}\). Write \(L_1\) for the corresponding simple ideal on the target side. The isomorphism may move the compact ideal, so we know little about \(L_1\) at this point.

Passing to the ideals of these two open sets gives
\[
 h:Z_i\longrightarrow Z'_j,\qquad
 \theta:T_i\otimes L_0\xrightarrow{\ \cong\ }T'_j\otimes L_1,
\]
where \(h\) is the homeomorphism of the slices in manifold coordinates. On each slice the fibres are simple, so the primitive ideals are precisely the kernels of evaluation. Consequently \(\theta\) carries the kernel at \(z\) onto the kernel at \(h(z)\). Denote the induced fibre isomorphism by \(\theta_z\). For \(g\in C_0(Z_i)\) and a section \(s\) we have
\[
 \theta(gs)(h(z))=\theta_z(g(z)s(z))=g(z)\theta(s)(h(z)).
\]
Thus \(\theta\) is linear over scalar functions after pullback by \(h\). Equivalently, it identifies the bundles
\[
 \mathcal E_i\otimes L_0\cong h^*(\mathcal E'_j\otimes L_1).
\]
Here tensoring a bundle by an algebra means tensoring by the constant bundle with that fibre.

Now evaluate at just one point. The two original fibres are both \(D\), so we obtain a fixed algebra isomorphism
\[
 D\otimes L_1\cong D\otimes L_0\cong D\otimes N.
\]
Every bundle under consideration absorbs the constant bundle with fibre \(D\). This follows on the compact base from the identity element for the bundle product and then by pullback. Hence for either matched pair \((\mathcal F,L_k)=(\mathcal E_i,L_0)\) or \((\mathcal E'_j,L_1)\) we have bundle isomorphisms
\[
 \mathcal F\otimes L_k
 \cong \mathcal F\otimes(D\otimes L_k)
 \cong \mathcal F\otimes(D\otimes N)
 \cong \mathcal F\otimes N .
\]
The middle arrow uses the same isomorphism at every point. This gives
\(\mathcal E_i\otimes N\cong h^*(\mathcal E'_j\otimes N)\)
without having to identify \(L_1\) itself.

Finally suppose \(\mathcal E_i=r^*\mathcal E\) and \(\mathcal E'_j=(r')^*(\mathcal E^\op)\) for maps to the torus \(X\), and \(r\) admits a section \(i_X:X\to Z_i\). Pulling the last isomorphism back by \(i_X\) gives
\[
 \mathcal E\otimes N\cong f^*(\mathcal E^\op)\otimes N,
 \qquad f=r'\circ h\circ i_X:X\to X.
\]
When \(N=\Oinf\), apply Theorem~\ref{thm:DP}(4) on this compact base. In both cases \(f\) must identify the four characteristic classes, contradicting the torus computation. This comparison also rules out stable isomorphisms after tensoring with any UHF algebra \(U\), since we may further tensor with \(\Q\) and use \(U\otimes\Q\cong\Q\). All these constant stabilizing algebras are self-opposite.

On either individual lens space in Example~\ref{ex:bundles}(2), the same comparison works with the ordinary twist. Tensoring with \(\Q\) sends its degree-three class to the rational image \(\eta_m\otimes1\) \cite[Corollaries 4.5 and 4.8]{DP}. After restriction to the compact base and, if necessary, application of Theorem~\ref{thm:DP}(4), an opposite match would force
\[
 f^*(-\eta_m\otimes1)=\eta_m\otimes1,\qquad \deg f=-1,
\]
contrary to \eqref{eq:lens-degree}. In Corollary~\ref{cor:zero-kk} we use lens spaces for a different purpose. Their first homology distinguishes components, while the torus carries the twist.

\subsection{Dadarlat--Brown inductive limit construction}
Dadarlat \cite{Dad00} constructed nonnuclear Popa algebras which
embed into AF algebras. Let us recall the idea in the form used
by Brown \cite[Section 5.3]{Brown2006}. Suppose
\(P\) is unital and \(\pi:P\to M_d\) is a unital representation.
Consider the embedding
\[
 \varphi:P\longrightarrow M_{m+d}(P),\qquad
 x\longmapsto \operatorname{diag}
 \big(\underbrace{x,\ldots,x}_{m},\pi(x)\otimes1_P\big).
\]
If \(\pi(x)\ne0\), then \(\varphi(x)\) is full. Thus, given enough
finite-dimensional representations, we can hope to make the
limit simple. For a trace \(\tau\)
on \(P\) we have
\[
 (\operatorname{tr}_{m+d}\otimes\tau)\varphi
 =\frac{m}{m+d}\tau+\frac{d}{m+d}\operatorname{tr}_d\pi .
\]
Brown takes \(m\) large compared
with \(d\) to retain information about \(\tau\).

We want all traces to agree in the limit, so we take \(m=1\)
and make the matrix part large. The first corner then has small
trace, yet on the comparison ideal we have
\[
 J_C(\varphi)(z)=\operatorname{diag}(z,0).
\]
There is one more point. In constructing \(P\) we introduce
unwanted classes in \(K_0\) coming from matrix summands. We shall
modify the first corner to remove these classes without changing
its action on \(J_C(P)\). We first construct \(P\).

\subsubsection{From matrix approximations to representations.}
A separable unital algebra \(B\) is quasidiagonal (QD) precisely when
there are unital completely positive (u.c.p.) maps
\(\varphi_n:B\to\mkn\) such that, for every \(x,y\in B\),
\[
 \lim_n\|\varphi_n(xy)-\varphi_n(x)\varphi_n(y)\|=0,
 \qquad \lim_n\|\varphi_n(x)\|=\|x\|.
\]
An algebra is residually finite-dimensional (RFD) if its
finite-dimensional representations separate points. We will use
QD maps on a quotient to construct an RFD algebra above it.

Write \(\operatorname{Cone}(H)=C_0((0,1],H)\) and \(SH=C_0((0,1),H)\).
Let \(A,D\) be separable \Cstar-algebras with \(A\) exact and \(D\)
nuclear. Form the unitizations
\[
 B_0=(\operatorname{Cone}(A)\oplus SD)^\sim
 \ \subset\
 B=(\operatorname{Cone}(A)\oplus\operatorname{Cone}(D))^\sim .
\]
Contraction of both cones gives a homotopy equivalence of \(B\)
with the scalars. Thus \(B\) is QD by Voiculescu's homotopy
invariance theorem \cite{Voi}. Restriction gives QD maps on \(B_0\).
Choosing \(\varphi_n\) on the larger algebra will let us compute
the ranks of projections by following these contractions.

For such a choice put
\[
 I_0=\bigoplus_n\mkn,\qquad
 \Phi(x)=(\varphi_n(x))_n,\qquad
 E=C^*(I_0,\Phi(B))\subset\prod_n\mkn ,
\]
where \(\bigoplus\) denotes the \(c_0\)-sum. Modulo \(I_0\) the
two limits above imply that \(\Phi\) induces an isometric
homomorphism. Identifying its image with \(B\) gives an extension
\[
 0\longrightarrow I_0\longrightarrow E
   \xrightarrow{q}B\longrightarrow0,\qquad q\Phi=\id_B.
\]
An extension is called \emph{semisplit} if its quotient map admits
a completely positive contractive right inverse. Here \(\Phi\)
is such a section. Restricting it to \(B_0\) also gives a section
for the extension with middle algebra \(E_0=q^{-1}(B_0)\).
Both extensions are quasidiagonal in the extension sense, since
the finite partial sums of the coordinate units form a central
approximate identity of projections for \(I_0\).

\begin{lemma}\label{lem:sseq}
Both \(E\) and \(E_0\) are separable, exact and RFD. The quotient
maps give the identifications
\[
 J_C(E)\cong J_C(B)\cong\operatorname{Cone}(J_C(A))
 \cong J_C(B_0)\cong J_C(E_0).
\]
\end{lemma}
\begin{proof}
Separability follows from the generators, and the coordinate
representations separate points. For exactness, first observe that
the spatial tensor product of the extension for \(E\) with any
algebra \(Y\) stays exact. Indeed \((\id_E-\Phi q)\otimes\id_Y\)
maps into \(I_0\otimes Y\) and fixes the kernel of \(q\otimes\id_Y\).

Now let \(L\) be an ideal of \(Y\) and \(x\in E\otimes Y\) vanish
over \(Y/L\). With identity tensor factors suppressed, write
\[
 x=\Phi(q(x))+\bigl(x-\Phi(q(x))\bigr).
\]
The first term lies in \(E\otimes L\) by exactness of \(B\).
The second belongs to \(I_0\otimes Y\) and vanishes over \(Y/L\),
so it lies in \(I_0\otimes L\) by nuclearity of \(I_0\).
This proves exactness of \(E\), hence also of its subalgebra \(E_0\).

Since \(I_0\) is nuclear, each quotient map identifies the
comparison kernels of its domain and range. In \(B\) and \(B_0\)
the quotient by \(\operatorname{Cone}(A)\) is nuclear. Exactness
of \(J_C\) and~\eqref{eq:nuclear} give the common kernel. The same
argument applies to the opposite extensions, keeping \(C\) fixed.
\end{proof}

\subsubsection{Coordinate ranks.}
By Brown--Dadarlat \cite[Theorem 8]{MR1396721}, both quasidiagonal
extensions above induce pure short exact sequences in \(K\)-theory.
Since \(E_0\subset E\) induces the identity on \(I_0\), comparison
of the two sequences gives
\[
 \ker\bigl(K_0(E_0)\to K_0(E)\bigr)
 \xrightarrow[\cong]{\,q_*\,}
 \ker\bigl(K_0(B_0)\to K_0(B)\bigr)=K_1(D).
\]
Every matrix coordinate factors through \(E\), so this lift has
zero coordinate ranks. These ranks separate \(K_0(I_0)\), hence
the lift is unique. Together with suspension and permanence of the
bootstrap category under semisplit extensions, this gives the following.

\begin{lemma}\label{lem:K-theory}
We have canonical identifications
\[
 \begin{aligned}
 K_0(E_0)&=\bZ[1_{E_0}]\oplus K_1(D)\oplus K_0(I_0),\\
 K_1(E_0)&=K_0(D),
 \end{aligned}
\]
where the \(K_1(D)\)-summand has zero rank at every matrix coordinate.
If \(D\) belongs to the \(KK\)-bootstrap category, so does \(E_0\).
\end{lemma}

Given countable abelian groups $G_0,G_1$, choose by the Kirchberg
range theorem \cite[Theorem 4.2.5]{KP} a UCT Kirchberg algebra $H$ with
$K_0(H)=G_1$, $K_1(H)=G_0$. For $G_0=G_1=0$ we can simply
omit this summand. For the finite construction take \(A=R\otimes T\)
and \(D=H\) in Lemma~\ref{lem:K-theory}. Write
\[
 P=E_0,\qquad F=B_0,\qquad \rho=q|_P:P\to F,\qquad d_j=k(j).
\]
Let \(\epsilon\) be the composition of \(\rho\) with the scalar
quotient of \(F\). Write \(\pi_j:P\to M_{d_j}\) for coordinate
evaluation, \(p_j\) for the corresponding central summand unit
and \(e_j\) for a rank-one projection in that summand.

Suppose we have used \(\pi_1,\ldots,\pi_n\) in the matrix part
of the connecting map. We can now replace these coordinates in
the first corner by the scalar character. Thus we put
\[
 z_n=\sum_{j\le n}p_j,\qquad
 \delta_n(x)=(1-z_n)x+\epsilon(x)z_n .
\]
Then \(\rho\delta_n=\rho\), whereas
\[
 \delta_n(e_j)=
 \begin{cases}0,&j\le n,\\ e_j,&j>n.\end{cases}
\]
Thus for \(j\le n\) only the matrix part records the rank of \(e_j\).

\subsection{Tracial approximation.}
For positive elements \(b,a\) write \(b\precsim a\) if there are
elements \(v_l\) in the stabilization such that
\(\|v_l^*av_l-b\|\to0\). This is Cuntz subequivalence.
For a projection \(b\) it means that \(b\) is Murray--von Neumann
equivalent to a projection in the hereditary algebra generated by
\(a\). We also use the usual perturbation estimate
\[
 \|a-b\|<\eta\quad\Longrightarrow\quad (b-\eta)_+\precsim a,
\]
where the positive part is taken by functional calculus.

We use tracially AF (TAF) in the sense of tracial rank zero \cite{Lin}.
For a simple unital algebra \(B\), given a finite set
\(\mathcal F\subset B\), a tolerance \(\eta>0\) and a nonzero
\(a\in B_+\), one requires a finite-dimensional subalgebra
\(L\subset B\) with unit \(f\) satisfying
\[
 \|[f,x]\|<\eta,\qquad
 \operatorname{dist}(fxf,L)<\eta\quad(x\in\mathcal F),
 \qquad 1-f\precsim a .
\]
In our construction the first diagonal block carries the comparison
kernel. All other blocks fit into \(L\). We will compare the omitted
projection with \(a\) inside a scalar matrix algebra.

\begin{theorem}\label{thm:TAFlim}

For each integer $q\ge2$ there is a simple separable unital exact
monotracial tracially AF algebra $B$ satisfying the UCT, with
\begin{align*}
 K_0(B)&=\mathbb Z[1/q]\oplus G_0,&[1_B]&=(1,0),&
 K_1(B)&=G_1,\\
 K_0(B)^+&=\{0\}\cup\{(d,g):d>0\}.
\end{align*}
Its trace generates the hyperfinite $\mathrm{II}_1$ factor. We have
\[
 J_C(B)\cong\mathcal K\otimes\operatorname{Cone}(J\otimes T)
\]
and the corresponding formula with $T^{\mathrm{op}}$ for
$B^{\mathrm{op}}$. For every UHF algebra $U$ (allowing $\mathbb C$),
$B\otimes U$ and $B\otimes U\otimes\mathcal O_\infty$ are each
stably distinct from their respective opposites.

\end{theorem}
\begin{proof}

We use \(\delta_n\) once, each of the first \(n\) representations
once, and as many copies of \(\epsilon\) as needed to make the
total size a power of \(q\). This last choice gives the summand
\(\mathbb Z[1/q]\).

Take \(k_1=1\) and \(k_{n+1}=m_nk_n\), where the \(m_n\) are
powers of \(q\) tending to infinity and exceeding
\(1+\sum_{j\le n}d_j\).
At stage $B_n=M_{k_n}(P)$ let \(\alpha_n:B_n\to B_{n+1}\)
be the matrix amplification of the
unital diagonal homomorphism
\[
 x\longmapsto\operatorname{diag}\big(
 \delta_n(x),\pi_1(x),\ldots,\pi_n(x),
 \epsilon(x),\ldots,\epsilon(x)\big)
 \quad\text{into } M_{m_n}(P).
\]
Numerical blocks have scalar entries times $1_P$ and character
copies fill the remaining space. The map admits a completely
positive contractive left inverse. Compress to the first block and
retain its $1-z_n$ part. For each $j\le n$, compress to the
corresponding numerical block, apply $\epsilon$ entrywise, and
place the result in the $p_j$ summand. These outputs have disjoint
central supports. This proves injectivity and gives the admissible
$KK$ limit criterion of \S~\ref{sec:comparison}. Reusing $B$ for the limit, we see that $B$ is in the bootstrap
category by Lemma~\ref{lem:K-theory}. It is separable, unital and exact.

\medskip\noindent\textit{\bf Simplicity and comparison.}
Every nonzero positive stage element is nonzero at some coordinate
$j$. If $j>n$, the first block retains that coordinate at every
step before transition $j$, where it appears in a numerical block.
If $j\le n$, use the very next transition. Compression to the
numerical block gives a nonzero positive scalar matrix. Compressing
further to a positive eigenvalue and rescaling gives a rank-one
projection. Consequently
the element Cuntz-dominates a scalar rank-one projection at some
later stage. This holds for every nonzero $a\in B_+$ by choosing a
positive stage approximation $b$ with
$\|a-b\|<\eta<\|b\|$ and using $(b-\eta)_+\precsim a$.
Scalar rank-one projections are full, so $B$ is simple.

Choose a scalar rank-one projection \(p\in B_h\) with \(p\precsim a\).
Identify stages with their images. For the given \(\mathcal F,\eta\)
choose \(n\ge h\) so large that \(m_n\ge k_h\) and each
\(x\in\mathcal F\) admits \(y\in B_n\) with \(\|x-y\|<\eta/3\).
At transition \(n\) let \(f\) support all blocks except the first
and put \(L=f(M_{k_{n+1}}\otimes1_P)f\). Then
\[
 [f,y]=0,\qquad fyf\in L,\qquad
 \|[f,x]\|\le 2\|x-y\|,\qquad
 \operatorname{dist}(fxf,L)\le\|x-y\|.
\]
Each transition repeats scalar matrices with multiplicity \(m_n\).
Thus in the scalar matrices at stage \(n+1\) we have
\[
 \operatorname{rank}(1-f)=k_n
 \ \le\ \frac{k_nm_n}{k_h}=\operatorname{rank}(p).
\]
It follows that \(1-f\precsim p\precsim a\), proving tracial rank zero.

\medskip\noindent\textit{\bf The trace and its von Neumann closure.}
Traces exist by compactness of the inverse system of nonempty
stage trace spaces. Each stage has a trace from the scalar character.
Every trace on \(B_{n+1}\) uses normalized matrix trace on the
matrix factor. In particular it gives the first block weight
\(1/m_n\). On all other blocks the stage image is scalar on \(P\),
so every trace has the same restriction there.

To see the contraction explicitly, let \(\sigma,\sigma'\) be
tracial states on \(B_{n+1}\), with coefficient traces
\(\omega,\omega'\) on \(P\). Write \(\operatorname{tr}_{k_n}\)
for normalized matrix trace. Then
\[
 (\sigma-\sigma')\alpha_n
 =\frac{1}{m_n}\bigl(\operatorname{tr}_{k_n}
             \otimes((\omega-\omega')\delta_n)\bigr).
\]
Since \(\|\omega-\omega'\|\le\|\sigma-\sigma'\|\), two limit
traces \(\tau,\tau'\) satisfy, for every \(l>n\),
\[
 \|(\tau-\tau')|_{B_n}\|
 \le \frac{2}{m_n\cdots m_{l-1}}
 =\frac{2k_n}{k_l}.
\]
Letting \(l\to\infty\) proves uniqueness. Simplicity gives
faithfulness.

The trace closure is \(M=\pi_\tau(B)''\) in the GNS representation
obtained by completing \(B\) in
\(\|x\|_{2,\tau}=\tau(x^*x)^{1/2}\) and acting by left multiplication.
The trace extends to a faithful normal tracial state on \(M\).
Extremality of \(\tau\) makes \(M\) a factor, since a nontrivial
central projection would decompose the trace. The unbounded sizes
of unital matrix subalgebras exclude finite type I.

For \(y\in B_n\) and the projection \(f\) above, \(fyf\in L\) and
\[
 \|y-fyf\|_{2,\tau}
 =\|(1-f)y(1-f)\|_{2,\tau}
 \le \|y\|\tau(1-f)^{1/2}
 =\frac{\|y\|}{\sqrt{m_n}}.
\]
By Kaplansky density and norm density of the stages, any bounded
finite set in \(M\) admits bounded approximants in a common stage
in this \(2\)-norm. Moving them to a sufficiently late stage makes
the displayed error arbitrarily small. Thus every such set can
be approximated in a single finite-dimensional unital subalgebra
\(L+\mathbb C(1-f)\). By the local criterion for hyperfiniteness,
\(M\) is the hyperfinite \(\mathrm{II}_1\) factor.

\medskip\noindent\textit{\bf Ordered \(K\)-theory.}
Under the corner identifications of stage groups, the $K_0$ map is
\[
 (r,g,(v_j)_j)\longmapsto
 \left(m_nr+\sum_{j\le n}v_j,\ g,\
              (\mathbf1_{\{j>n\}}v_j)_j\right).
\]
Indeed $\delta_n$ deletes the initial coordinate generators, and
their ranks move into the scalar summand through the numerical
blocks. The zero-rank lift is fixed by uniqueness. The $K_1$ map
is the identity through the quotient, since numerical maps vanish
on $K_1$. Every finite coordinate tail eventually disappears.
Thereafter the scalar coordinate identifies with $r/k_n$ at
stage $n$. Thus the scalar group and its unit are
\[
 \bigcup_n k_n^{-1}\mathbb Z=\mathbb Z[1/q],\qquad
 [1_{B_n}]\longmapsto k_n/k_n=1 .
\]
For \(g\in G_0\) represent its zero-rank lift by a difference of
projections in \(M_t(P)\). This same difference represents \(g\)
in corner coordinates at every stage. The normalized trace there
divides the ordinary matrix trace pairing by \(k_n\), whence
\[
 |\tau_*(0,g)|\le t/k_n\quad\text{for every }n,\qquad
 \tau_*(d,g)=d .
\]
Faithfulness forces strict positivity of $d$ on every
nonzero positive class. Conversely, write $g=[b]-N[1_P]$ for a
matrix projection $b$, using the complement of a subtractand.
When $d>0$, choose $n$ so that $dk_n$ is integral and at least
$N$. Adding a scalar projection of rank $dk_n-N$ to $b$ realizes
$(d,g)$.

\medskip\noindent\textit{\bf The comparison kernel.}
On comparison kernels only the first block survives, since all
other blocks factor through matrices. Under $\rho$ this block
acts identically on the coefficient kernel. Thus the connecting
maps are first-corner embeddings. By continuity as explained
in \S~\ref{sec:comparison} and Lemma~\ref{lem:sseq},
\[
 J_C(B)\cong\varinjlim_n M_{k_n}(J_C(P))
 \cong\mathcal K\otimes\operatorname{Cone}(J_C(A))
 \cong\mathcal K\otimes\operatorname{Cone}(J\otimes T).
\]
The opposite calculation uses
$R^{\mathrm{op}}\cong R$. The slice obstruction applies with base
$X\times(0,1]$, after further tensoring by $\mathcal Q$ to absorb
$U$. This proves both stable distinctions.

\end{proof}

\subsection{Inductive limits of dimension-drop algebras}
We would like to repeat the preceding construction with only
two projections in the limit. Even one nontrivial projection at
a finite stage would persist under our embeddings. Following Jiang and Su \cite{JS},
we impose relatively prime multiplicities at the two ends of
an interval. In the interior we allow coefficients in a unitized
cone. Contracting the cone recovers the usual dimension-drop
algebra up to homotopy, while the interior still carries the
comparison ideal.

Let $D$ be a nonzero separable exact residually finite-dimensional algebra.
Write $H=(C_0((0,1])\otimes D)^\sim$, with scalar quotient
$r:H\to\mathbb C$. We use the forced unitization. For coprime $p,q$ let
\[
 V_{p,q}=\{f\in C([0,1],M_{pq}(H)):
 f(0)\in M_p\otimes 1_q,\quad f(1)\in 1_p\otimes M_q\}.
\]
Here and below the endpoint matrices have scalar entries. Thus the
scalar subalgebra is the prime dimension-drop algebra
\[
 Z_{p,q}=\{g\in C([0,1],M_{pq}):
 g(0)\in M_p\otimes1_q,\quad g(1)\in1_p\otimes M_q\}.
\]
We also write $r:V_{p,q}\to Z_{p,q}$ for the entrywise scalar
quotient, and $\iota$ for the inclusion. To see the homotopy explicitly,
write $f(t)=r(f(t))+x(t)$ with $x(t)\in M_{pq}(C_0((0,1],D))$,
and extend $x(t)$ by zero at the cone vertex. Define
\[
 H_s(f)(t)=r(f(t))+\big[h\longmapsto x(t)(sh)\big],
 \qquad 0\leq s\leq1.
\]
These are unital homomorphisms. They preserve both endpoint conditions
because $x(0)=x(1)=0$. Uniform continuity on the square gives norm
continuity of $s\mapsto H_s(f)$ for each $f$. Thus $H_0=\iota r$,
$H_1=\mathrm{id}$ and $r\iota=\mathrm{id}$.

\begin{theorem}\label{thm:DDlim}

There is a unital injective inductive system of these blocks whose
limit $V$ is simple, separable, exact and monotracial. Its trace generates
the hyperfinite $\mathrm{II}_1$ factor. The unit is a $KK$-equivalence,
the scaled ordered $K_0$ is $(\mathbb Z,\mathbb Z_{\geq0},1)$,
$K_1=0$, and the only projections in $V$ are $0,1$. Moreover
\[
 J_C(V)\cong\mathcal K\otimes C_0((0,1)\times(0,1])\otimes J_C(D).
\]

\end{theorem}
\begin{proof}

Let us first ignore the endpoints. Given a finite-dimensional
representation \(\sigma\), we would like to use
\[
 f\longmapsto\big[t\mapsto
 f(t)\oplus\underbrace{\sigma(f)\oplus\cdots\oplus\sigma(f)}_{m}\big].
\]
The first summand preserves the comparison ideal. We choose \(\sigma\) to
be nonzero on a prescribed finite set of nonzero positive elements
and \(m\) large enough that the constant summands account for
almost all of every trace.

The trouble is that the required multiplicities at zero and one
may differ. We keep the copies of \(\sigma\) common to both ends
and deform the excess copies to endpoint evaluations. We need
two elementary observations.

\smallskip\noindent\textit{\bf The paths.}
Fix a finite list of nonzero positive elements in the current block
and $0<\varepsilon<1$. There is a unital representation
$\sigma:V_{p,q}\to M_{pqd}$ nonzero on every listed element.
Indeed interior evaluations separate by continuity. At such a point
use cone evaluations followed by finite-dimensional representations
of $D$, extended unitally, or the scalar quotient. These separate $H$.
Take a finite direct sum, so $d$ is the sum of the dimensions used on
$H$. The path $\sigma\circ H_s$, traversed from $s=1$ to $s=0$,
ends at a direct sum of scalar evaluations, with repetitions. Move
each evaluation point linearly to $i\in\{0,1\}$. With the factors
ordered by copies, this gives continuous paths of representations
\[
 \rho_i(0)(f)=\sigma(f),\qquad
 \rho_i(1)(f)=f(i)^{\oplus d}\in M_{pqd}.
\]
Here $f(i)$ denotes the full $pq$ by $pq$ endpoint matrix, including
its repetitions.

\smallskip\noindent\textit{\bf The multiplicities.}
Choose distinct large primes \(a,b\) prime to \(pq\) and set
\[
 p'=pa,\qquad q'=qb,\qquad N=ab,\qquad p'q'=Npq.
\]
Then $p'$ and $q'$ are coprime. Reserve one block of size $pq$ for
the copy of $f(t)$. The largest numbers of copies of $\sigma$ fitting
in the remaining space with the required divisibilities are
\[
 m_0=q'\left\lfloor\frac{N-1}{dq'}\right\rfloor,\qquad
 m_1=p'\left\lfloor\frac{N-1}{dp'}\right\rfloor.
\]
Put $m=\min(m_0,m_1)$ and $M=\max(m_0,m_1)$. Since $d$ was fixed
before choosing $a,b$, we can arrange
\[
 1-\frac{dm}{N}
 \leq \frac{1+d\max(p',q')}{N}
 =\frac{1}{ab}+d\max\left(\frac p b,\frac q a\right)
 <\varepsilon .
\]
In particular \(m\geq1\).

\smallskip\noindent\textit{\bf The connecting map.}
We fill the unused places with copies of \(r(f(t))\), which
agrees with \(f(t)\) at both ends. Put
\[
 \begin{aligned}
 \Delta(f)(t)={}& f(t)\oplus \sigma(f)^{\oplus m}\\
 &{}\oplus \rho_1(t)(f)^{\oplus(m_0-m)}
       \oplus \rho_0(1-t)(f)^{\oplus(m_1-m)}\\
 &{}\oplus r(f(t))^{\oplus(N-1-dM)}.
 \end{aligned}
\]
Zero multiplicities are omitted. All summands after the first have
scalar entries, viewed in $H$ via its unit. At most one of the two
path summands occurs, and its multiplicity is $M-m$. Thus the total
number of blocks of size $pq$ is $1+dm+d(M-m)+(N-1-dM)=N$.

At the endpoints, up to permutation, the preceding formula reads
\[
 \Delta(f)(i)=\sigma(f)^{\oplus m_i}
              \oplus f(i)^{\oplus(N-dm_i)},\qquad i=0,1.
\]
Write $f(0)=x_0\otimes1_q$ and $f(1)=1_p\otimes x_1$.
At zero, $q'$ divides $m_0$, and $b$ divides both $N$ and $m_0$.
Hence $b$ copies of $f(0)$ at a time supply $qb=q'$ repetitions of
$x_0$. Similarly, at one, $p'$ divides $m_1$ and $a$ divides
$N-dm_1$, so $a$ copies of $f(1)$ supply $pa=p'$ repetitions of
$x_1$. More explicitly the two smaller endpoint matrices are
\[
 \begin{aligned}
 y_0&=\sigma(f)^{\oplus(m_0/q')}
       \oplus x_0^{\oplus((N-dm_0)/b)}\in M_{p'},\\
 y_1&=\sigma(f)^{\oplus(m_1/p')}
       \oplus x_1^{\oplus((N-dm_1)/a)}\in M_{q'}.
 \end{aligned}
\]
Permuting the coordinates in this order gives $y_0\otimes1_{q'}$
and $1_{p'}\otimes y_1$, respectively. The permutations are
independent of $f$. Join their unitaries by a continuous path
$u:[0,1]\to U(M_{p'q'})$, using connectedness of the unitary group.
We now have the required unital homomorphism
\[
 \gamma:V_{p,q}\to V_{p',q'},\qquad
 \gamma(f)(t)=u(t)\Delta(f)(t)u(t)^* .
\]
Its first diagonal summand before conjugation ensures injectivity.

In fact there is a completely positive contractive left inverse.
Let $v:\mathbb C^{pq}\to\mathbb C^{p'q'}$ include the first block.
For $g\in V_{p',q'}$ put
\[
 L(g)(t)=v^*u(t)^*g(t)u(t)v.
\]
At zero the permuted first block occupies the same $p$ slots in each of $q$
distinct repetitions among the $q'$ repetitions of the endpoint matrix.
Thus even for an arbitrary target element the compression there lies
in $M_p\otimes1_q$. At one the corresponding compression lies in
$1_p\otimes M_q$. Thus $L$ takes values in $V_{p,q}$, and
$L\gamma=\mathrm{id}$ by construction.
Composing these retractions on successive stages gives compatible
retractions from the limit onto each stage, converging pointwise in norm
to the identity after inclusion. In particular the system is admissible.

\medskip\noindent\textit{\bf Simplicity.}
Begin for instance at \((2,3)\) and let \(\varepsilon\) tend to zero.
At each stage enumerate the nonzero cuts $(x-r_0)_+$ of a countable
dense set of positives by positive rational thresholds $r_0$. At step
$n$ test the images of the first $n$ entries from each of the first
$n$ stages (using all available entries for a finite list).
Each tested element has full image. In an interior fibre its constant
matrix block contains a nonzero scalar entry, which generates the full
matrix algebra over $H$ as an ideal. At the endpoints its image is
nonzero. Every irreducible representation factors through a fibre by
centrality of the interval functions. Thus the image is full globally.
A nonzero ideal of the limit meets some stage nontrivially, since
otherwise the quotient would be isometric on a dense union. Approximating
a norm-one positive element of this intersection to within $1/4$ and
cutting at $1/2$ gives a listed element in the ideal. This proves
simplicity. Separability and exactness follow at once from the blocks.

\medskip\noindent\textit{\bf The trace and its von Neumann closure.}
Each stage admits tracial states, for instance by endpoint evaluation.
An extreme tracial state factors through
a fibre, since its factor representation sends central functions to
scalars. In the interior the trace is a normalized matrix trace times
a trace on $H$. At an endpoint the unique fibre trace is the restriction
of such a trace on the ambient matrix algebra. We may therefore
compute the pullback of an extreme trace using $\Delta$ at a single
point, since conjugation by the scalar matrix $u(t)$ preserves the
ambient trace. The $m$ constant copies of $\sigma$ occupy $mpqd$
of the $Npq$ coordinates. With $\operatorname{tr}_k$ denoting
normalized matrix trace, this gives
\[
 \tau\circ\gamma
 =\frac{dm}{N}\operatorname{tr}_{pqd}\circ\sigma
  +\left(1-\frac{dm}{N}\right)\eta_\tau
\]
for a tracial state $\eta_\tau$ on the source block. The possible
right hand sides form a weak$^*$ compact convex set, so this formula
holds for all target traces. In particular
\[
 \|\tau_1\circ\gamma-\tau_2\circ\gamma\|
 \leq 2(1-dm/N)<2\varepsilon .
\]
The inverse limit of the nonempty compact trace spaces is nonempty
by the finite intersection property. On any fixed stage, the distance
between the restrictions of two limit traces is bounded by the above
estimate at every later step, since pullback is contractive. Letting
$\varepsilon$ tend to zero proves uniqueness. Simplicity makes this
trace faithful.

In the formula for $\gamma$ replace the first block by $r(f(t))$,
keeping the same conjugation. This gives an element $g\in Z_{p',q'}$,
since the replacement agrees with $f$ at both endpoints. The difference
is supported, before conjugation, on a block of relative size $1/N$.
For every target trace the same fibre calculation gives
\[
 \|\gamma(f)-g\|_{2,\tau}^2
 \leq \frac1N\sup_t\|f(t)-r(f(t))\|^2
 \leq \frac{4}{N}\|f\|^2 .
\]
Thus any finite subset of the tracial von Neumann closure can be
approximated in $2$-norm by elements of one such scalar subalgebra,
using density and taking a sufficiently late step. Its von Neumann
closure is finite type I (the algebra is subhomogeneous), hence admits
finite-dimensional approximation in $2$-norm. The local approximation
criterion for hyperfiniteness applies. The factor is infinite-dimensional
by faithfulness and injectivity of the stages.

\medskip\noindent\textit{\bf Ordered \(K\)-theory.}
Consider the endpoint extension
\[
 0\longrightarrow C_0((0,1),M_{pq})\longrightarrow Z_{p,q}
 \longrightarrow M_p\oplus M_q\longrightarrow0 .
\]
The quotient records the two smaller endpoint matrices. Identifying
matrix $K_0$ by rank, the six-term sequence reduces to
\[
 0\longrightarrow K_0(Z_{p,q})\longrightarrow\mathbb Z^2
 \xrightarrow{\ \partial\ }\mathbb Z
 \longrightarrow K_1(Z_{p,q})\longrightarrow0 .
\]
For the full interval algebra the boundary map takes the difference
of endpoint ranks, up to a choice of sign. Naturality for the inclusion
of $Z_{p,q}$ multiplies the first rank by $q$ and the second by $p$.
Thus, with the corresponding sign convention,
\[
 \partial(x,y)=qx-py,\qquad
 \ker\partial=\mathbb Z(p,q),\qquad
 \operatorname{im}\partial=\mathbb Z ,
\]
where the last two equalities use coprimality. The unit maps to
$(p,q)$. The extension also places $Z_{p,q}$ in the bootstrap class.
Thus the unit inclusion is a $K$-isomorphism between bootstrap
algebras, hence a $KK$-equivalence by the UCT.

The homotopy at the beginning of the subsection transfers this
equivalence to $V_{p,q}$. Each connecting map carries one unit
inclusion to the next, so it too is a $KK$-equivalence. To spell out
the limit step, for every separable coefficient algebra $F$ the
inverse systems $KK_j(V_{p_n,q_n},F)$ have isomorphic bonding maps
in both degrees. Their derived limits vanish. By admissibility the
Milnor sequence therefore gives
\[
 KK_j(V,F)\cong\varprojlim_n KK_j(V_{p_n,q_n},F)
           \cong KK_j(\mathbb C,F),
\]
where the composite is pullback by the unit of $V$. By naturality
this unit is a $KK$-equivalence. In particular $K_1(V)=0$ and
$K_0(V)=\mathbb Z[1_V]$. Under the identification $[1_V]\mapsto1$
the trace pairing is the inclusion $\mathbb Z\hookrightarrow\mathbb R$.
It sends positive classes to nonnegative numbers, and every nonnegative
integer is represented by a sum of units. This gives the claimed order.
A projection in $V$ must have integral trace in $[0,1]$, so faithfulness
forces it to be zero or one. Faithfulness on matrices also gives stable
finiteness.

\medskip\noindent\textit{\bf The comparison kernel.}
A section in the kernel of the scalar retraction vanishes at
both interval endpoints and at the cone vertex. Thus
\[
 \ker r=M_{pq}\otimes C_0((0,1)\times(0,1])\otimes D .
\]
The quotient $Z_{p,q}$ is nuclear, so the tensor extension diagrams give
\[
 J_C(V_{p,q})=J_C(\ker r)
 \cong M_{pq}\otimes C_0((0,1)\times(0,1])\otimes J_C(D).
\]
Indeed the maximal tensor row is always exact, the minimal row is
exact by exactness of $C$, and the quotient comparison is injective.
We can compute the induced map inside the ambient interval algebra.
The kernel above embeds there even on the maximal tensor side because
$\ker r$ is also an ideal in $C([0,1],M_{pq}(H))$. All diagonal paths
except the first factor through nuclear scalar matrix paths and kill
the tensor kernel.
Consequently the induced map on the kernel is
\[
 z(t,h)\longmapsto
 u(t)\operatorname{diag}\big(z(t,h),0\big)u(t)^* .
\]
These conjugations can be removed simultaneously. Starting with
$w_1=1$, take at the next stage
\[
 w_{n+1}(t)=\operatorname{diag}(w_n(t),1)u(t)^* .
\]
These unitaries act on the kernel, where sections vanish at both
endpoints. Conjugation by $w_n$ then intertwines the system with the
ordinary corner system. Since the matrix sizes tend to infinity,
the corner limit replaces the matrix factor by $\mathcal K$.
Continuity of the tensor kernels for the injective limit proves the
formula.

\end{proof}

\subsection{Purely infinite algebras and prescribed \texorpdfstring{\(K\)}{K}-groups}\label{sec:realization}

Here we have more freedom in choosing the diagonal maps. A
nonzero projection in \(\Oinf\) can have class \(0\) or \(-1\).
We shall use the former to make the limit simple and the latter
to cancel the extra copy of \(\mathbb Z\) introduced by adjoining
a unit. A full corner will then give the prescribed unit class.

The same construction serves two purposes. For Theorem~\ref{thm:pure}
we start with the desired \(K\)-groups. For Corollary~\ref{cor:zero-kk}
we first need an algebra \(H\) with
\[
 K_*(H)=0,\qquad K_*(J_C(H))\ne0.
\]
We explain how mapping cones enter the second problem before
giving the common construction.

\subsubsection{Mapping cones.}
Let \(\varphi:N\to B\) be a homomorphism. Its mapping cone fits
into the semisplit extension
\[
 \begin{gathered}
 C_\varphi=\{(a,f)\in N\oplus C_0([0,1),B):f(0)=\varphi(a)\},\\
 0\longrightarrow SB\longrightarrow C_\varphi
 \xrightarrow{(a,f)\mapsto a}N\longrightarrow0,\qquad
 a\longmapsto\bigl(a,t\mapsto(1-t)\varphi(a)\bigr)
 \quad\text{a c.p.c.\ section}.
 \end{gathered}
\]
Pulling back the cone extension of \(B\) gives, up to the
suspension sign, the exact sequence
\[
 K_{i+1}(N)\xrightarrow{\varphi_*}K_{i+1}(B)
 \longrightarrow K_i(C_\varphi)\longrightarrow
 K_i(N)\xrightarrow{\varphi_*}K_i(B).
\]
If \(N\) is nuclear and \(\varphi_*\) is an isomorphism in both
degrees, the two functors therefore give
\begin{equation}\label{eq:cone-test}
 K_*(C_\varphi)=0,\qquad
 J_C(C_\varphi)\cong J_C(SB)\cong S J_C(B).
\end{equation}

Here is how we obtain such a \(\varphi\) for Corollary~\ref{cor:zero-kk}.
Suppose \(B\) is separable and unital with properly infinite unit.
Choose \(N\) by the range theorem with the pointed groups of \(B\).
Since \(N\) is nuclear and satisfies the UCT, we have a surjection
\[
 KK_{\rm nuc}(N,B)=KK(N,B)
 \xrightarrow{\ \Gamma\ }\operatorname{Hom}_{\mathbb Z}^{0}
                  (K_*(N),K_*(B)).
\]
Here the superscript denotes degree-preserving homomorphisms.
The equality on the left uses nuclearity of the source.
Lift the pointed isomorphism to \(x\). Gabe's existence theorem
\cite[Theorem A]{Gabe} applies because the target contains a full
properly infinite projection. Its unital clause gives
\[
 \Gamma(x)([1_N])=[1_B]
 \quad\Longrightarrow\quad
 \exists\,\varphi:N\to B\ \text{unital with }[\varphi]=x .
\]

\begin{theorem}\label{thm:realization}
Let \(H\) be separable and exact and \(u\in K_0(H)\).
There is a simple separable unital exact purely infinite
\(\Oinf\)-absorbing algebra \(F(H,u)\) such that
\[
 \begin{aligned}
 (K_0(F(H,u)),[1_{F(H,u)}],K_1(F(H,u)))&\cong(K_0(H),u,K_1(H)),\\
 J_C(F(H,u))\otimes\K&\cong J_C(H)\otimes\Oinf\otimes\K,\\
 J_C(F(H,u)^\op)\otimes\K&\cong J_C(H^\op)\otimes\Oinf\otimes\K .
 \end{aligned}
\]
If \(H\) satisfies the UCT, so does \(F(H,u)\).
\end{theorem}
\begin{proof}
Put \(D=\Oinf\) and \(B=H^\sim\otimes D\), adjoining an external
unit even when \(H\) is unital. Write \(r\) and \(j\) for the
quotient and its constant section:
\[
 0\longrightarrow H\otimes D\longrightarrow B
 \xrightarrow{r}D\longrightarrow0,\qquad
 j(d)=1\otimes d,\qquad rj=\id_D .
\]
Consider a diagonal map of the form
\[
 \alpha(b)=\operatorname{diag}\big(b,j\theta r(b),j\beta(b)\big)
 \quad\text{in }M_3(B).
\]
For any homomorphisms \(\theta:D\to D\) and \(\beta:B\to D\),
the last two summands vanish on the comparison ideal by nuclearity
of \(D\). We want the last summand to be full on every nonzero
positive element and the induced map on \(K_*(H)\oplus K_*(D)\)
to be \((x,y)\mapsto(x,0)\). It suffices to arrange
\[
 \theta_*=-\id,\qquad \beta\ \text{injective},\qquad \beta_*=0.
\]

For two canonical isometries \(s_1,s_2\in D\) put
\[
 \begin{aligned}
 e&=1-s_1s_1^*-s_2s_2^*,& [e]&=-[1_D],\\
 f&=1-s_1s_1^*,           & [f]&=0 .
 \end{aligned}
\]
Both projections are nonzero. Iterating a pair of isometries in
\(eDe\) gives countably many with orthogonal ranges. Universality
therefore gives
\[
 \theta:D\longrightarrow eDe\subset D,\qquad
 \theta(1)=e,\qquad \theta_*=-\id_{K_0(D)}.
\]
For the other map, projection classification gives
\(f\sim f\oplus f\). A row partial isometry implementing this
equivalence gives two isometries in \(fDf\) whose range projections
sum to \(f\). Combining this with Kirchberg's embedding theorem
for separable exact algebras \cite{BO} gives an injection
\[
 \beta:B\lhook\joinrel\longrightarrow\mathcal O_2
 \lhook\joinrel\longrightarrow fDf\subset D,\qquad \beta_*=0 .
\]

Let \(B_n=M_{3^{n-1}}(B)\) and use the corresponding matrix
amplifications of \(\alpha\) as connecting maps.
First-block compression is a c.p.c.\ left inverse. Denote the
separable exact limit by \(B_\infty\). For a nonzero positive
stage element the last compression is nonzero in the constant
matrix algebra over \(D\). By simplicity of \(D\), the generated
ideal contains that block's unit, which is full in the next stage.
This argument applies at every later transition, even though the
maps can be nonunital. Every nonzero limit ideal meets a stage,
since otherwise the quotient map would be isometric on a dense
union. Thus \(B_\infty\) is simple.

In the splitting \(K_*(B)=K_*(H)\oplus K_*(D)\) the three diagonal
blocks contribute, respectively,
\[
 \alpha_*(x,y)=(x,y)+(0,-y)+(0,0)=(x,0).
\]
Consequently \(K_*(B_\infty)\cong K_*(H)\). On comparison ideals
the quotient \(D\) is nuclear and both constant blocks factor
through \(D\). Hence
\[
 \begin{aligned}
 J_C(B)&\cong J_C(H)\otimes D,\\
 J_C(\alpha)(z)&=\operatorname{diag}(z,0,0),\\
 J_C(B_\infty)&\cong J_C(H)\otimes D\otimes\K
                    \qquad\text{by \eqref{eq:kernel-limit}} .
 \end{aligned}
\]
The same computation on opposites uses \(D^\op\cong D\).

Finally put \(E=B_\infty\otimes D\otimes\K\). It is simple and
purely infinite. Tensorial idempotence of \(D\) preserves the
comparison formula. Choose \(p\in E\) with
\[
 p\ne0,\qquad [p]=u\in K_0(E)\cong K_0(H),\qquad F(H,u)=pEp .
\]
Fullness and the corner facts above give the three asserted
identifications and absorption. If \(H\) is in the bootstrap
category, so are \(B\) by the split extension, \(B_\infty\) by
admissibility, and \(E\) and \(pEp\) by \(KK\)-equivalence.
\end{proof}

\section{Proofs of main theorems}

\begin{proof}[Proof of Theorem~\ref{thm:pure}]

Choose a UCT Kirchberg algebra \(H_0\) realizing the two groups by the Kirchberg--Phillips range theorem and take
\[
 H=C_0((0,1])\otimes R\otimes T\ \oplus\ H_0 .
\]
The first summand is contractible and the second is nuclear. Hence
\[
 K_*(H)=K_*(H_0),\qquad J_C(H)=C_0((0,1])\otimes J\otimes T .
\]
Both summands belong to the bootstrap category. Apply
Theorem~\ref{thm:realization} with the prescribed unit class \(u\).
Writing \(A=F(H,u)\) and \(L=J\otimes\Oinf\otimes\Q\otimes\K\), we get
\[
 \begin{aligned}
 J_C(A\otimes\Q\otimes\K)&\cong C_0((0,1])\otimes T\otimes L,\\
 J_C(A^\op\otimes\Q\otimes\K)&\cong C_0((0,1])\otimes T^\op\otimes L .
 \end{aligned}
\]
The slice argument of \S~\ref{sec:slices} on \(X\times(0,1]\) rules out an isomorphism.
Since \(U\otimes\Q\cong\Q\), this proves the assertion for every \(U\).

\end{proof}

\begin{proof}[Proof of Corollary~\ref{cor:zero-kk}]

Fix the hyperbolic choice of group above, so the inclusion
\(\mathcal K\hookrightarrow J\) has a retraction. Let \(S\) range over the
sets of primes containing \(2\). Write \(L_p=L(p,1)\) for the
three-dimensional lens space with fundamental group \(\mathbb Z/p\).
Use the torus bundle with section algebra \(T\) over \(X=\mathbb T^{15}\)
and put
\[
 D_S=C_0(\mathbb R^{18})\oplus
       \bigoplus_{p\in S}^{c_0}\bigl(T\otimes C(L_p)\bigr),
 \qquad
 B_S=(R\otimes D_S)^{\sim}\otimes\mathcal O_\infty .
\]
Here \(D_S\) is nuclear and \(B_S\) is separable, exact and unital.
The unital copy of \(\Oinf\) makes \(1_{B_S}\) properly infinite.
Tensoring the scalar quotient with \(\id_{\Oinf}\) gives a nuclear quotient \(\Oinf\). Hence
\[
 J_C(B_S)\cong J\otimes D_S\otimes\mathcal O_\infty .
\]
The analogous formula for the opposite replaces \(T\) by
\(T^{\mathrm{op}}\), using the self-oppositeness of \(R\) and
\(\mathcal O_\infty\).

Apply the range and existence argument of \S~\ref{sec:realization} to
\(B_S\). We obtain a unital map \(\varphi_S:N_S\to B_S\) from a
UCT Kirchberg algebra inducing an isomorphism on both \(K\)-groups.
For \(H_S=C_{\varphi_S}\), formula~\eqref{eq:cone-test} gives
\[
 K_*(H_S)=0,\qquad
 J_C(H_S)\cong C_0(\mathbb R)\otimes J\otimes D_S\otimes\Oinf .
\]
The cone is separable and exact by its semisplit extension.
For the opposite cone the formula replaces \(T\) by \(T^\op\).

Apply Theorem~\ref{thm:realization} to \(H_S\) and set
\(A_S=F(H_S,0)\otimes\mathcal Q\). These algebras are simple, separable,
unital, exact, purely infinite and absorb both \(\mathcal O_\infty\)
and \(\mathcal Q\). Matrix stability and continuity give
\(K_*(A_S)=0\). With the new notation
\(P_\infty=\mathcal K\otimes\mathcal Q\otimes\mathcal O_\infty\), we obtain
\[
 J_C(A_S)\otimes\mathcal K
   \cong C_0(\mathbb R)\otimes D_S\otimes J\otimes P_\infty .
\]
Again the same computation applies to the opposite.

Project onto the Euclidean summand and use the retraction
\eqref{eq:compact-retract}. We obtain a split surjection
\[
 J_C(A_S)\otimes\K\twoheadrightarrow
 C_0(\mathbb R^{19})\otimes\K\otimes P_\infty .
\]
Its section includes the Euclidean summand and the compact ideal.
Using \(K_i(C_0(\mathbb R^d)\otimes P_\infty)=K_{i-d}(P_\infty)\) by
Bott periodicity, we obtain a direct summand
\[
 K_1\bigl(C_0(\mathbb R^{19})\otimes\K\otimes P_\infty\bigr)
 \cong K_0(P_\infty)\cong\mathbb Q
 \quad\text{in }K_1(J_C(A_S)).
\]
By \eqref{eq:identity-test},
\[
 [\id_{A_S}]\ne0\quad\text{in }KK(A_S,A_S),
 \qquad K_*(A_S)=0 .
\]
Thus both algebraic terms of the UCT sequence vanish while its
middle group contains the nonzero identity.

Finally the manifold components in the displayed tensor kernel are
\[
 \mathbb R^{19},\qquad
 M_p=\mathbb R\times X\times L_p\quad(p\in S).
\]
On the Euclidean term we may insert the trivial rational bundle
since \(P_\infty\otimes\mathcal Q\otimes\mathcal K\cong P_\infty\).
The manifolds all have dimension \(19\). The slice argument of \S~\ref{sec:slices} therefore
applies across the disjoint union. In detail, the image of a connected
open manifold slice lies over a single component, and invariance of
domain there and for the inverse identifies it with an entire open
slice. Start on each component with the open point supplied by
\(\mathcal K\subset J\). The first homology groups distinguish the components:
\[
 H_1(\mathbb R^{19};\mathbb Z)=0,\qquad
 H_1(M_p;\mathbb Z)=\mathbb Z^{15}\oplus\mathbb Z/p .
\]
Thus a stable isomorphism to \(A_{S'}\) or to its opposite gives
\(S\subseteq S'\), and the inverse gives equality.

For an isomorphism to an opposite, apply the bundle comparison on
the slice with \(p=2\). The four rational characteristic classes
there are the pullbacks of \(a,b,c,abc\) under \(M_2\to X\).
Their product relation survives since this projection has a section.
On the opposite slice they are the pullbacks of
\(-a,b,-c,-abc\). The product of the first three equals the fourth
on the original slice and its negative on the opposite slice, with
nonzero fourth class in each case. Naturality and multiplicativity
of cohomological pullback rule out the homeomorphism required by the
bundle comparison. There are continuum many choices of \(S\), as
claimed.

\end{proof}

\begin{proof}[Proof of Theorem~\ref{thm:projectionless}]

In Lemma~\ref{lem:sseq} take \(A=R\otimes T\) and set the auxiliary summand \(D\) equal to zero. The resulting algebra \(P=E_0\) is separable, exact and residually finite-dimensional, with
\[
 J_C(P)\cong C_0((0,1])\otimes J\otimes T
\]
by Lemmas~\ref{lem:nuclear} and~\ref{lem:sseq}. We may therefore take \(D=P\) in Theorem~\ref{thm:DDlim}. Writing \(L=(0,1)\times(0,1]\times(0,1]\), we obtain
\[
 J_C(V)\cong C_0(L)\otimes T\otimes J\otimes\mathcal K .
\]
For $V^{\mathrm{op}}$ one obtains the same formula with
$T^{\mathrm{op}}$, by taking opposites throughout the construction
and identifying $R^{\mathrm{op}}$ with $R$. For a UHF algebra $U$,
a stable isomorphism to the opposite after tensoring with $U$ or
$U\otimes\mathcal O_\infty$ would persist after tensoring with
$\mathcal Q$. By Lemma~\ref{lem:nuclear} the nuclear factors pass through $J_C$, and each is
isomorphic to its opposite. The slice argument of \S~\ref{sec:slices} therefore applies
over $X\times L$ in both cases. This connected manifold with corners
retracts by deformation onto $X$, so the same characteristic-class
contradiction holds on its cohomology ring.

\end{proof}

\begin{proof}[Proof of Corollary~\ref{thm:finite}]

Take \(G_0=G_1=0\) in Theorem~\ref{thm:TAFlim}.

\end{proof}

\section*{AI USE DECLARATION}
The results of this paper are not generated by any AI tools or LLMs.

\end{document}